\documentclass[12pt,a4paper]{amsart}

\usepackage[T1,OT1]{fontenc}
\usepackage{amssymb,amsmath,esint,enumitem}
\usepackage{fullpage,adjustbox}
\usepackage[hidelinks,pdfstartview=,pdfpagemode=UseNone]{hyperref}

\allowdisplaybreaks
\makeatletter
\@namedef{subjclassname@2020}{\textup{2020} Mathematics Subject Classification}
\renewcommand{\@defaultbiblabelstyle}[1]{[#1]}
\makeatother

\newtheorem{thm}[equation]{Theorem}
\newtheorem{lem}[equation]{Lemma}

\theoremstyle{definition}
\newtheorem{definition}[equation]{Definition}

\theoremstyle{remark}
\newtheorem{rmk}[equation]{Remark}
\numberwithin{equation}{section}

\begin{document}

\title{Global weighted Orlicz estimates and solvability for fully nonlinear elliptic equations}

\author{Ye Du}
\address{Department of Mathematics, Pusan National University, Busan 46241, Republic of Korea}
\email{duye1233@pusan.ac.kr}

\author{Jeongmin Han}
\address{Department of Mathematics and Creative Research Institute, Soongsil University, Seoul 06978,
Republic of Korea}
\email{jeongmin.han@ssu.ac.kr}

\author{Mikyoung Lee}
\address{Department of Mathematics and Institute of Mathematical Science, Pusan National University, Busan 46241, Republic of Korea}
\email{mikyounglee@pusan.ac.kr}

\date{\today}
\subjclass[2020]{35B65, 35J60, 46E30}
\keywords{fully nonlinear elliptic equations, weighted Orlicz spaces,
Calder\'{o}n--Zygmund estimates, recession operator, asymptotic convexity}

\begin{abstract}
We establish global weighted Orlicz estimates and solvability
for the Dirichlet problem for fully nonlinear uniformly
elliptic equations in bounded $C^{1,1}$ domains.
The original operator need not be convex in the Hessian
variable. Instead, we assume that its recession operator
is convex in this variable and has sufficiently small
spatial mean oscillation.
The approximation error is bounded uniformly in the
spatial variable by a sufficiently small multiple of the
Hessian norm plus a fixed nonnegative constant.
Under suitable growth conditions on the Orlicz function
and Muckenhoupt conditions on the weight, we prove the
existence of a unique $L^\gamma$-viscosity solution for
some $\gamma>n$.
The solution and its derivatives up to second order
belong to the same weighted Orlicz space as the datum,
with their norms controlled by the norm of the datum
and the additive constant in the approximation bound.
The proof combines measure estimates for noncontact sets
near the boundary with a weighted dyadic covering argument
to obtain local estimates. Boundary flattening and a
finite covering argument then yield the global estimate.
\end{abstract}
\maketitle

\section{Introduction}\label{sect:intro}

In this paper, we study the following Dirichlet problem for uniformly elliptic fully nonlinear equations:
\begin{equation}\label{eq:1}
\left\{\begin{alignedat}{2}
F\left(D^2 u,Du,u, x\right)&= f &\;&\text{in } \Omega, \\
u &=0 &\;&\text{on } \partial \Omega ,
\end{alignedat}\right.
\end{equation}
where $\Omega$ is a bounded domain in $\mathbb{R}^n$, $n\ge2$, with its boundary $\partial\Omega \in C^{1,1}$.
The operator $F$ is continuous and proper, and its dependence
on the gradient and zero-order variables is Lipschitz, as
specified in the structural condition \eqref{eq:2}. Our aim is to establish global weighted Orlicz estimates
and solvability
without requiring convexity of $F$ in the Hessian variable.
We assume that its limiting
behavior for Hessian matrices of large norm is described
by a convex operator.

Caffarelli's seminal work \cite{Caf89} marked a major advance
in the regularity theory of fully nonlinear elliptic
equations by establishing interior $W^{2,p}$ a priori
estimates for viscosity solutions when $p>n$.
His approach derives these estimates from $C^{1,1}$
regularity for homogeneous equations with frozen
coefficients, together with sufficiently small
oscillation in the spatial variable.
This connection provides a basic method for studying
Hessian integrability in fully nonlinear equations.
Convexity or concavity in the Hessian variable guarantees
the required $C^{1,1}$ estimates; see
\cite{Ev82,Kry84,CCbook95}.
The range of admissible exponents was subsequently
extended to $p>n-\varepsilon$ in \cite{Esc93}, where
$\varepsilon>0$ depends only on the dimension and
the ellipticity constants.
Related interior a priori estimates for the Hessian
in BMO and generalized Campanato--John--Nirenberg spaces
were obtained in \cite{CH03}.
Winter \cite{Win09} subsequently developed the
corresponding boundary theory and obtained global estimates
and solvability for equations involving $D^2u$, $Du$ and $u$.
Sobolev solvability for fully nonlinear elliptic and
parabolic equations in domains under convexity and
VMO-type assumptions was established in \cite{DKL13}.
Further developments in weighted Lebesgue and weighted
Orlicz spaces under convexity assumptions can be found
in \cite{BLO17,BLP16}.

Sobolev regularity beyond convex operators has been
investigated under several structural assumptions.
Krylov \cite{Kry13} established existence and uniqueness
in $W^{2,p}$, $p>n$, for a class of nonconvex elliptic
equations under relaxed convexity and spatial
mean-oscillation assumptions. Further existence results
in \cite{Kry17} allow a remainder with sufficiently small
linear growth in the Hessian and require only continuity,
rather than Lipschitz continuity, in the lower-order variables.
These results rely on averaged approximation of the
principal part by spatially independent convex operators
for sufficiently large Hessian matrices.
Dong and Krylov \cite{DK19} established weighted Sobolev
estimates within this framework, including estimates
near a flat boundary, and obtained mixed-norm estimates
under additional assumptions.

Another approach to nonconvex equations relates Hessian
integrability to the behavior of the operator for Hessian
matrices of large norm.
Pimentel and Teixeira \cite{PT16} developed this approach
through the recession operator and established interior
$W^{2,p}$ estimates, $p>n$, under $C^{1,1}$ estimates
for the associated homogeneous equation.
In our setting, the recession operator is defined by
\[
 F^\star(X,0,0,x)
 :=\lim_{\mu\to0^+}\mu F(\mu^{-1}X,0,0,x),
\]
provided the limit exists.
Approximation and compactness relate regularity estimates
for homogeneous equations associated with $F^\star$
to Hessian integrability for solutions of the original equation.
Lee
\cite{Lee19} obtained interior weighted Orlicz estimates
within this framework, including equations with lower-order
terms.
For the Dirichlet problem, global $W^{2,p}$ estimates
under suitable assumptions on the recession operator
were obtained in \cite{daR19}.
More recently, Byun, Han and Lee \cite{BHL25}
established global estimates for the Dirichlet problem
in generalized Orlicz spaces, under convexity and small
mean oscillation assumptions on the recession operator,
together with suitable structural conditions on the
generalized Orlicz function.
These results cover variable exponent and double phase
growth under the corresponding assumptions.
Related global estimates for oblique derivative problems
were established in $W^{2,p}$ spaces \cite{BdSFR23}
and weighted Orlicz spaces \cite{Bes24}.

In this paper, we assume that $F^\star$ exists and is convex in the
Hessian variable, together with the approximation
condition \eqref{cond:relative} and the small
mean-oscillation condition \eqref{eq:9}.
Under these hypotheses, together with the structural
assumptions on $F$ and suitable conditions on the growth
function and the weight, we prove that for every
$f\in L_w^\Psi(\Omega)$, there exists a unique
$L^\gamma$-viscosity solution $u\in W_w^{2,\Psi}(\Omega)$
of \eqref{eq:1}, for a suitable $\gamma>n$, satisfying
\[
\|u\|_{W^{2,\Psi}_w(\Omega)}
\le c\bigl(\|f\|_{L^{\Psi}_w(\Omega)}+K\bigr),
\]
where  $K\ge0$ is the additive constant in \eqref{cond:relative} and the constant $c$ is independent of $f$, $u$ and $K$.
Here $\Psi$ is an $N$-function and $w$ is a Muckenhoupt
weight.
Their precise restrictions, the normalization of
$F$, and the dependence of the constants are stated in
Theorem~\ref{thm:main}.
When $K=0$, the norm of the datum alone controls the solution and its derivatives up to second
order in the same weighted Orlicz space.
With $w\equiv1$ and $\Psi(t)=t^p$, $p>n$, this
reduces to a global $W^{2,p}$ estimate under the corresponding
assumptions.

Our result provides a boundary and solvability theory
corresponding to the interior estimates of \cite{Lee19},
and incorporates Muckenhoupt weights and Orlicz growth
into the global Dirichlet setting of \cite{daR19}.
In comparison with \cite{BLO17,BLP16}, convexity is imposed
on the recession operator, so the original operator may
be nonconvex. The admissible
weights also distinguish the present setting from
\cite{BHL25}: its uniform normalization condition on the
generalized Orlicz function, when specialized to product
growth, forces the weight to be bounded above and bounded
away from zero. The Muckenhoupt weights considered here
need not be bounded above or bounded away from zero.

Our proof follows the perturbation approach introduced
by Caffarelli \cite{Caf89} and developed in
\cite{CCbook95,Lee19,PT16}, combining approximation
by solutions of frozen homogeneous equations with
measure estimates for contact sets.
We adapt this approach to the boundary problem
in weighted Orlicz spaces.
An essential point is to treat the gradient and zero-order
terms directly in the normalized equation.
Local rescaling makes the corresponding Lipschitz
constants small, allowing us to derive the Hessian
estimate without assuming weighted Orlicz integrability
of the gradient beforehand.
At a flat boundary, comparison with a frozen homogeneous equation yields a Lebesgue measure estimate for the noncontact set, with a paraboloid opening independent of the prescribed measure bound.
This independence allows the measure bound to be chosen according to the Orlicz growth in the summation leading to the weighted Orlicz estimate.
A weighted dyadic covering argument then yields a
power decay estimate for the weighted measure of the
noncontact set. Summing this estimate and applying
the maximal-function inequality in \cite{KeTo82}
(cf. Lemma~\ref{lem11}), we obtain the local weighted
Orlicz estimate.
To obtain global estimates on general $C^{1,1}$ domains,
we verify that the coordinate transformations preserve the required approximation bounds and the Muckenhoupt class of the weight.
The additional coefficient oscillation produced by these transformations is controlled on small neighborhoods by the $C^{1,1}$ regularity of the boundary.
The gradient terms introduced by these transformations
are covered by the lower-order dependence allowed in
the local estimates.
 A finite covering and the ABP maximum principle complete the global estimate.
Approximation of the datum and stability of viscosity
solutions then establish existence, while comparison
with the resulting strong solution proves uniqueness.

The paper is organized as follows. Section~2 contains the
preliminary material and the main theorem.
In Section~\ref{sec:local}, we prove the interior and
flat-boundary estimates. Section~\ref{sec:global} contains
the global estimate and the existence and uniqueness proof.

\section{Preliminaries and main result}
\subsection{Notation}

We write
$\mathbb R^n_+:=\{x\in\mathbb R^n:x_n>0\}$.
For $y\in\mathbb R^n$ and $r>0$, let
\(
 B_r(y):=\{x\in\mathbb R^n:|x-y|<r\} \) and
 \(
 B_r^+(y):=B_r(y)\cap\mathbb R^n_+.
\)
For $k\in\{1,\ldots,n\}$ and
$y=(y_1,\ldots,y_k)\in\mathbb R^k$, we denote by
\[
 Q_r^k(y):=
 \prod_{i=1}^k
 \left(y_i-\frac r2,y_i+\frac r2\right)
\]
the cube centered at $y$ with side length $r$.
When the center is the origin, we simply write
$B_r=B_r(0)$, $B_r^+=B_r^+(0)$ and $Q_r^k=Q_r^k(0)$.
For a function $g:\mathbb R^n\to\mathbb R$, we denote
its gradient and Hessian by
\(
 Dg=(D_1g,\ldots,D_ng),
 D^2g=(D_{ij}g)_{1\le i,j\le n},
\)
respectively, where
\(
 D_i g=D_{x_i}g=\frac{\partial g}{\partial x_i},
 D_{ij}g=D_{x_ix_j}g
 =\frac{\partial^2g}{\partial x_i\partial x_j},
  i,j=1,\ldots,n.
\)
For a measurable set $U\subset\mathbb R^n$ with
$0<|U|<\infty$ and $g\in L^1(U)$, we write
\[
 \overline g_U:=\fint_U g(x)\,dx
 =\frac1{|U|}\int_U g(x)\,dx
\]
for the average of $g$ over $U$, where $|U|$ denotes
the $n$-dimensional Lebesgue measure of $U$.

\subsection{Weighted Orlicz space}
To deal with the weighted Orlicz space, we need to introduce the concept of an $N$-function and its properties. A function $\Phi:[0,\infty) \to[0,\infty)$ is said to be an \emph{$N$-function} if it is convex, continuous and increasing, and satisfies $\Phi(0)=0$, $\Phi(t)>0$ for all $t>0,$
$$
\lim _{t \to\infty} \Phi(t)=+\infty, \quad \text { and } \quad \lim _{t \to 0^{+}} \frac{\Phi(t)}{t}=\lim _{t \to \infty} \frac{t}{\Phi(t)}=0.
$$
\begin{definition}
    For an $N$-function $\Phi$, we say that $\Phi$ satisfies the $\Delta_2$-condition $\left(\Phi \in \Delta_2\right)$ if there exists a constant $\ell_1>1$ such that
    $$
    \Phi(2 t) \leq \ell_1 \Phi(t) \quad \text { for all } t>0.
    $$
    We say that $\Phi$ satisfies the $\nabla_2$-condition $\left(\Phi \in \nabla_2\right)$ if there exists a constant $\ell_2>1$ such that
    $$
    \Phi(t) \leq \frac{1}{2 \ell_2} \Phi\left(\ell_2 t\right) \quad \text { for all } t>0.
    $$
    Furthermore, $\Phi$ is said to satisfy $\Delta_2 \cap \nabla_2$-condition $\left(\Phi \in \Delta_2 \cap \nabla_2\right)$ if $\Phi$ satisfies both the $\Delta_2$-condition and the $\nabla_2$-condition.
\end{definition}

Note that from the definition of $\Delta_2$-condition, we see that if $\Phi\in \Delta_2$ with $\ell_1$, then
\begin{equation}\label{eq:32}
\Phi(\rho t)\le \ell^{\log_{2}\rho +1}_1\Phi(t)
\end{equation}
for every $t>0$ and $\rho>1$.

Let $w$ be a weight, that is, a locally integrable nonnegative function on $\mathbb{R}^n$ that takes values in $(0,\infty)$ almost everywhere. We identify the weight $w$ with the measure
$$
w(E)=\int_{E}w(x)dx
$$
for the Lebesgue measurable set $E\subset \mathbb{R}^n$.

\begin{definition}
    Let $1<q<\infty$. We say that $w$ is a weight in the \emph{Muckenhoupt class} $A_q$, or an \emph{$A_q$ weight}, if $w$ is a locally integrable nonnegative function on $\mathbb{R}^n$ with
    $$
    [w]_q:=\sup _B\left(\fint_B w(x) d x\right)\left(\fint_B w(x)^{-\frac{1}{q-1}} d x\right)^{q-1}<\infty,
    $$
    where the supremum is taken over all balls $B \subset \mathbb{R}^n$. If $w$ is an $A_q$ weight, we write $w \in A_q$, and $[w]_q$ is called the $A_q$ \emph{constant of $w$}.
\end{definition}

We note that the Muckenhoupt classes $A_q$ are monotone in $q$, more precisely, $A_{q_1}\subset A_{q_2}$ for $1<q_1\le q_2<\infty.$ Moreover, the $A_q$ condition is invariant under translation, dilation and multiplication by a positive scalar.
One significant property of $A_q$ weights is the following lemma, known as the reverse doubling property.

\begin{lem}\label{lem10}
Let $w\in A_q$ for some $q\in(1,\infty)$.
There exist constants $c_0=c_0(n,q)>0$,
$c_1=c_1(n,q,[w]_q)\ge1$, and
$c_2=c_2(n,q,[w]_q)>0$ such that
\[
 c_0[w]_q^{-1}
 \left(\frac{|D|}{|U|}\right)^q
 \le \frac{w(D)}{w(U)}
 \le c_1\left(\frac{|D|}{|U|}\right)^{c_2}
\]
for every ball or cube $U\subset\mathbb R^n$
and every measurable set $D\subset U$.
\end{lem}

For further properties of $A_q$ weights, including a proof of Lemma \ref{lem10}, we refer to \cite{Gra09, Ste93, Tur00}.

Combining the dyadic Calder\'on--Zygmund decomposition
with Lemma~\ref{lem10}, we obtain the following weighted
version of \cite[Lemma 4.2]{CCbook95}.

\begin{lem}[Weighted dyadic covering lemma]
\label{lem:weighted-dyadic}
Let $Q_0$ be a cube and let $w\in A_q$ for some $q>1$.
There exist constants $c_A\ge1$ and $\theta>0$,
depending only on $n,q,[w]_q$, such that the following holds.

Let $D\subset E\subset Q_0$ be measurable sets and
let $\tau\in(0,1)$. Suppose that
\begin{enumerate}
 \item[(a)] $|D|\le\tau|Q_0|$;
 \item[(b)] if $Q$ is a proper dyadic subcube of $Q_0$
 satisfying $|D\cap Q|>\tau|Q|$, then
 $\widehat Q\subset E$, where $\widehat Q$ is the
 dyadic predecessor of $Q$.
\end{enumerate}
All inclusions are understood modulo null sets.
Then
\(
 w(D)\le c_A\tau^\theta w(E).
\)
\end{lem}

\begin{proof}
The proof follows that of \cite[Lemma 4.2]{CCbook95},
with the weighted estimate obtained using Lemma~\ref{lem10}.
For completeness, we provide the details below.

We use the dyadic Calder\'on--Zygmund decomposition.
By (a), we have
\[
 \frac{|D\cap Q_0|}{|Q_0|} = \frac{|D|}{|Q_0|} \le\tau.
\]
We subdivide $Q_0$ into $2^n$ dyadic cubes.
Whenever a subcube $Q$ satisfies
$|D\cap Q|\le\tau|Q|$, we subdivide it further
into $2^n$ dyadic cubes and repeat the procedure.
Cubes satisfying $|D\cap Q|>\tau|Q|$ are selected
and are not subdivided further.

In this way, we obtain a family $\{Q_k\}$ of proper
dyadic subcubes with pairwise disjoint interiors such that
\[
 |D\cap Q_k|>\tau|Q_k|,
 \qquad
 |D\cap\widehat Q_k|\le\tau|\widehat Q_k|\qquad \text{ for any }  k \ge 1.
\]

If $x\in Q_0\setminus\bigcup_k Q_k$ and $x$ does not lie
on any dyadic boundary, then $x$ belongs to a nested
sequence $\{R_m\}$ of unselected dyadic cubes such that
 $\operatorname{diam}(R_m) \to 0$ as $m \to \infty$ and
 \(
|D\cap R_m|\le\tau |R_m|
  \)
  for any $m \ge 1$.
By the Lebesgue differentiation theorem,

\[
 \chi_D(x)
 =\lim_{m\to\infty}\fint_{R_m}\chi_D(y)\,dy
 =\lim_{m\to\infty}\frac{|D\cap R_m|}{|R_m|}
 \le\tau<1
\]
for almost every $ x\in Q_0\setminus\bigcup_k Q_k$. Then $ \chi_D(x) =0$ for almost every $ x\in Q_0\setminus\bigcup_k Q_k$, and hence,
\(  \left|D\setminus\bigcup_k Q_k\right|=0, \) which implies that
$ D \subset \bigcup_k Q_k$, except for a set of measure zero.

Consider the predecessors $\widehat Q_k$.
After discarding repetitions and cubes contained in
other members of this family, denote the remaining
cubes by $\widetilde Q_l$. They are pairwise disjoint up to
their boundaries and have the same union as the
original family.
 Moreover,
\[
 D\subset\bigcup_k Q_k\subset\bigcup_l \widetilde Q_l
 \qquad \text{ and } \qquad
 |D\cap \widetilde Q_l|\le\tau|\widetilde Q_l| \quad\text{ for any }  l\ge 1.
\]
Since $|D\cap Q_k|>\tau|Q_k|$ and (b) holds, we obtain that $\widetilde Q_l\subset E$.

From Lemma~\ref{lem10}, we derive
\[
 w(D\cap \widetilde Q_l)
 \le c_1
 \left(\frac{|D\cap \widetilde Q_l|}{|\widetilde Q_l|}\right)^{c_2}
 w(\widetilde Q_l)
 \le c_1\tau^{c_2} w(\widetilde Q_l).
\]
Hence,
we conclude that
\[
 w(D)
 =\sum_l w(D\cap \widetilde Q_l)
 \le c_1\tau^{c_2}\sum_l w(\widetilde Q_l)
 =c_1\tau^{c_2}
   w\bigg(\bigcup_l \widetilde Q_l\bigg)
 \le c_1\tau^{c_2} w(E).
\]
Taking $c_A=c_1$ and $\theta=c_2$ completes the proof.

\end{proof}

We now introduce weighted Orlicz spaces and their associated norms, as well as the corresponding weighted Orlicz-Sobolev spaces. Let $U$ be a bounded domain in $\mathbb{R}^n$. Given a weight $w$ and an $N$-function $\Phi\in\Delta_2 \cap \nabla_2$, the \emph{weighted Orlicz space} $L_w^{\Phi}(U)$ is defined as the collection of all Lebesgue measurable functions $g$ on $U$ such that
$$
\int_U \Phi(|g(x)|) w(x) \ d x<+\infty.
$$
Under the assumption $\Phi \in \Delta_2 \cap \nabla_2$, this weighted Orlicz space $L_w^{\Phi}(U)$ is a reflexive Banach space when equipped with the \emph{Luxemburg norm}
$$
\|g\|_{L_w^{\Phi}(U)}=\inf \left\{k>0: \int_U \Phi\left(\frac{|g(x)|}{k}\right) w(x) d x \leq 1\right\} .
$$
Moreover, the \emph{weighted Orlicz-Sobolev space} $W_w^{2, \Phi}(U)$ is defined as the set of all functions $g$ in $L_w^{\Phi}(U)$ whose weak derivatives $D^\alpha g$ belong to $L_w^{\Phi}(U)$ for all multi-indices $\alpha$ with $|\alpha| \leq 2$. Its norm is given by
$$
\|g\|_{W_w^{2, \Phi}(U)}:=\|g\|_{L_w^{\Phi}(U)}+\|D g\|_{L_w^{\Phi}(U)}+\left\|D^2 g\right\|_{L_w^{\Phi}(U)} .
$$

The following lemma comes from classical measure theory and basic properties of the $N$-function $\Phi$; see \cite[Lemma 4.6]{BOPS16} for its proof.

\begin{lem} \label{lem12}
    Let $\Phi$ be an $N$-function satisfying $\Delta_2\cap\nabla_2$-condition and suppose $w\in A_q$ for some $1<q<\infty$. Let $\eta>0$ and $M>1$ be constants. Then for any nonnegative measurable function $g$ in $U$, we have
    $$
    g\in L^{\Phi}_w(U) \quad \text{ if and only if }\quad \mathcal{S}:=\sum_{j\ge1}\Phi(M^j)w(\{x\in U:g(x)>\eta M^j\})<\infty
    $$
    and moreover,
    $$
    c^{-1}\mathcal{S}\le \int_{U}\Phi(|g(x)|)w(x)dx\le c(w(U)+\mathcal{S}),
    $$
    where $c$ is a positive constant depending only on $\eta,M,\Phi$ and $[w]_q$.
\end{lem}

We observe that if $\Phi\in \Delta_2\cap\nabla_2$, then there exist two constants $\gamma_1,\gamma_2$ with $1<\gamma_1\le \gamma_2<\infty $ such that
\begin{equation}\label{eq:3}
c^{-1}\min\{\tau^{\gamma_1},\tau^{\gamma_2}\}\Phi(t)\le \Phi(\tau t)\le c\max\{\tau^{\gamma_1},\tau^{\gamma_2}\}\Phi(t)\quad \text{ for } \tau,t\ge0,
\end{equation}
where the constant $c$ is independent of $\tau$ and $t$ (see \cite{GuPe77, JLW07, KoKr91}), which leads to the following inclusions between weighted Orlicz spaces and weighted Lebesgue spaces:
\[
L^{\infty}\subset L^{\gamma_2}_w\subset L^{\Phi}_w\subset L^{\gamma_1}_w
\subset L^1_w.
\]
Note from \cite{KrRu61} that
\begin{equation} \label{eq:5}
\int_U\Phi\left(\frac{|g(x)|}{\|g\|_{L^{\Phi}_w(U)}}\right)
w(x)\,dx=1
\end{equation}
for every nonzero function $g\in L^{\Phi}_w(U)$. Then combining \eqref{eq:3} and \eqref{eq:5}, we can get that
\begin{equation}\label{eq:6}
    \|g\|_{L^\Phi_w(U)}-1 \le \int_{U}\Phi(|g(x)|)w(x)dx\le c(\|g\|^{\gamma_2}_{L^{\Phi}_w(U)}+1),
\end{equation}
where the constant $c>1$ is independent of $g$; see \cite{KrRu61}.

We now recall that the \emph{lower index} of $\Phi$ is defined by
$$
i(\Phi)=\lim_{\tau\to 0^+}\frac{\log(h_{\Phi}(\tau))}{\log \tau}=\sup_{0<\tau<1}\frac{\log(h_{\Phi}(\tau))}{\log \tau},
$$
where
$$
h_{\Phi}(\tau)=\sup_{t>0}\frac{\Phi(\tau t)}{\Phi(t)} \quad \text{ for } \tau>0.
$$
It should be noted that $i(\Phi)$ is equal to the supremum of those $\gamma_1$ satisfying the above inequality (\ref{eq:3}) with $\tau\ge1$. In particular, we have $i(\Phi)>1$.

We have the following embedding lemma that will be used in the proof of the main theorem; see \cite[Lemma 2.5]{BLO17}.
\begin{lem} \label{emb}
    Let $\Phi$ be an $N$-function satisfying $\Delta_2 \cap \nabla_2$-condition, $w \in A_{i(\Phi)}$ and $f\in L^{\Phi}_w(U)$. Then there exists $\tilde{q}=\tilde{q}\left(n,\Phi,i(\Phi),[w]_{i(\Phi)}\right)$ with $1<\tilde{q}<i(\Phi)$ such that $f\in L^{\tilde{q}}(U)$ with the estimates
    $$\|f\|_{L^{\tilde{q}}(U)}\le c\|f\|_{L^{i(\Phi)-\tilde{\varepsilon}}_w(U)}\le c\|f\|_{L^{\Phi}_w(U)},$$
where $0<\tilde{\varepsilon}<i(\Phi)-1$ depends on
$n,\Phi,i(\Phi),[w]_{i(\Phi)}$, and $c$ also depends on
$U$ and $w$, including the weighted measure
$w(U)$.
\end{lem}

Throughout the paper, the dependence of constants on $w$ includes
the weighted measures of the domains under consideration and
the embedding constants in Lemma~\ref{emb}.
For $\Psi(t)=\Phi(t^n)$, the Luxemburg definition and Lemma~\ref{emb} applied to $|f|^n$ give
\[
 \|f\|_{L_w^\Psi(U)}=\bigl\||f|^n\bigr\|_{L_w^\Phi(U)}^{1/n} \quad
 \text{ and } \quad
 \|f\|_{L^{n\tilde q}(U)}\leq c(U,w)\|f\|_{L_w^\Psi(U)}.
\]

Let us recall that the Hardy-Littlewood maximal operator $\mathcal{M}$ is defined on the Lebesgue space $L^1_{\text{loc}}(\mathbb{R}^n)$ by
$$
\mathcal{M}g(y)=\sup_{r>0}\fint_{B_r(y)}|g(x)|dx
$$
at each point $y\in \mathbb{R}^n$, and for a locally integrable function $g:\mathbb{R}^n\to\mathbb{R}$. The maximal function $\mathcal{M}$ is bounded on the weighted Orlicz spaces; see \cite{KeTo82} and \cite[Theorem 2.1.1]{KoKr91} for its proof and more details.

\begin{lem}\label{lem11}
    Let $\Phi$ be an $N$-function satisfying $\Delta_2\cap\nabla_2$-condition and $w\in A_{i(\Phi)}$. Then
    $$
    \int_{\mathbb{R}^n}\Phi(|g(x)|)w(x)dx\le \int_{\mathbb{R}^n}\Phi (\mathcal{M}g(x))w(x)dx \le c\int_{\mathbb{R}^n}\Phi(|g(x)|)w(x)dx
    $$
    holds for all $g\in L^{\Phi}_w(\mathbb{R}^n)$, where a positive constant $c=c(n,\Phi,[w]_{i(\Phi)})$ is independent of $g$.
\end{lem}

\subsection{Basic settings}
In this subsection, we introduce the structure condition of the equation in \eqref{eq:1}.
 The fully nonlinear operator $F=F(X,z,s,x): S(n)\times \mathbb{R}^n\times \mathbb{R}\times \overline{\Omega} \to \mathbb{R}$ is a Carath\'{e}odory function (that is, $F(X,z,s,x)$ is measurable in $x$ for all $(X,z,s)$ and continuous in $(X,z,s)$ for a.e. $x\in \Omega$), where $S(n)$ is the set of $n\times n$ real symmetric matrices. We also assume that there exist constants $\Lambda\ge n\lambda>0$ and $\kappa,\nu\ge0$ such that
\begin{equation}\label{eq:2} \begin{aligned}
    \mathcal{P}^{-}_{\lambda,\Lambda/n}(X-Y)-\kappa|z-\tilde{z}|-\nu|s-\tilde{s}|&\le F(X,z,s,x)-F(Y,\tilde{z},\tilde{s},x)\\
    &\le \mathcal{P}^{+}_{\lambda,\Lambda/n}(X-Y)+\kappa|z-\tilde{z}|+\nu|s-\tilde{s}|
\end{aligned}\end{equation}
for all $X,Y\in S(n), \;z, \tilde{z}\in \mathbb{R}^n,\;s, \tilde{s}\in \mathbb{R}$ and  every $x\in \overline{\Omega}$, where $\mathcal{P}^{+}_{\lambda,\Lambda}, \mathcal{P}^{-}_{\lambda,\Lambda}$ are \emph{Pucci extremal operators} defined by
$$ \mathcal{P}^{-}_{\lambda,\Lambda}(X):=\lambda\sum_{\mu_i>0}\mu_i+\Lambda\sum_{\mu_i<0} \mu_i \text{\quad and \quad}  \mathcal{P}^{+}_{\lambda,\Lambda}(X):=\lambda\sum_{\mu_i<0}\mu_i+\Lambda\sum_{\mu_i>0} \mu_i$$
for eigenvalues $\mu_i$ of $X$. Note that the above condition (\ref{eq:2}) implies the uniform ellipticity of $F$, which means there exist constants $\lambda$ and $\Lambda$ with $\Lambda\ge \lambda>0$ such that
$$\lambda\|Y\|\le F(X+Y,z,s,x)-F(X,z,s,x)\le \Lambda\|Y\|$$
for all $X,Y\in S(n),\; Y\ge 0$ and every $x\in\overline{\Omega}$,
where $\|Y\|:=\sup_{|x|=1}|Yx|$.
We use the operator norm for Hessians,
that is, $|D^2u|=\|D^2u\|$.

Throughout the paper, we assume that $F$ is proper
in the zero-order variable, namely,
\begin{equation}\label{cond:proper}
 F(X,z,s,x)\le F(X,z,t,x)
 \quad\text{whenever }s\ge t.
 \tag{P}
\end{equation}

\subsection{Auxiliary lemmas}
Here we recall some important lemmas that will be used to derive our result. The first lemma is the following comparison principle for fully nonlinear operators, which can be found in \cite[Theorem 2.10]{CCKS96}.

\begin{lem} \label{lem:com}
 Assume that $F$ satisfies the structural condition \eqref{eq:2} and the condition \eqref{cond:proper}.
    Suppose that $\Omega$ is a bounded domain and that
$f\in L^p(\Omega)$, $p>n$. Let $u_1\in W^{2,p}_{\rm loc}(\Omega)\cap C(\overline\Omega)$ be a strong supersolution and $u_2\in C(\overline\Omega)$ an $L^p$-viscosity subsolution of the equation $F\left(D^2 u, Du,u, x \right)=f(x)$ in $\Omega$, respectively, with $u_1 \geq u_2$ on $\partial \Omega$.
Then we have $u_1 \geq u_2$ in $\Omega$.
The same conclusion holds if $u_2$ is a strong subsolution in $W^{2,p}_{\rm loc}(\Omega)$ and $u_1$ is an $L^p$-viscosity supersolution.
\end{lem}

We use the following stability lemma; see \cite[Theorem 3.8]{CCKS96} and \cite[Proposition 1.5]{Win09}.
\begin{lem} \label{sta}
    For $k \in \mathbb{N}$, let $\Omega_k \subset \Omega_{k+1}$ be an increasing sequence of bounded domains and $\Omega:=\cup_{k \geq 1} \Omega_k$. Let $F$ and $F_k$ be measurable in $x$ and satisfy the structure condition (\ref{eq:2}). Assume that for $p>n,\; f \in L^p(\Omega)$ and $f_k \in L^p\left(\Omega_k\right)$, and that $u_k \in C\left(\Omega_k\right)$ are $L^p$-viscosity subsolutions (supersolutions, respectively) of $F_k\left(D^2 u_k, Du_k, u_k, x\right)=f_k$ in $\Omega_k$. Suppose that $u_k \rightarrow u$ locally uniformly in $\Omega$, and for $B_r\left(x_0\right) \Subset \Omega$ and $\varphi \in W^{2, p}\left(B_r\left(x_0\right)\right)$
    \begin{equation} \label{eq:11}
    \|s-s_k\|_{L^p(B_r(x_0))}\longrightarrow0,
    \end{equation}
    where $s(x)=F\left(D^2 \varphi, D\varphi, u,x\right)-f(x)$ and $s_k(x)=F_k\left(
D^2 \varphi, D\varphi, u_k, x\right)-f_k(x)$. Then $u$ is an $L^p$-viscosity subsolution (supersolution) of
    $$
    F\left(D^2 u, Du,u,x\right)=f \quad \textrm{in } \Omega .
    $$
    Moreover, if $F$ and $f$ are continuous, then $u$ is a $C$-viscosity subsolution (supersolution) provided that (\ref{eq:11}) holds for $\varphi \in C^2\left(B_r\left(x_0\right)\right)$.
\end{lem}

Let $U$ be an open bounded set and $M$ be a positive constant. A paraboloid with opening $M$ is a function of the form
$$
P(x)=l_0+l(x)\pm\frac{M}{2}|x|^2,
$$
where $l_0$ is a constant and $l$ is linear. The paraboloid is convex in the case $+$ and concave in the case $-$.

Given a continuous function $u:U\to \mathbb{R}$, we define
$$
\underline{\mathcal{G}}_M(u,U):=\left\{x_0\in U: \begin{array}{l}
\text{ there is a concave paraboloid } P \text{ with opening } M \text{ such }\\
\text{ that }P(x_0)=u(x_0) \text{ and } P(x)\le u(x) \text{ for any } x\in U
\end{array}\right\}
$$
and $\underline{\mathcal{A}}_M(u,U):=U\setminus \underline{\mathcal{G}}_M(u,U)$. We further set
$$
\mathcal{G}_M(u,U):=\underline{\mathcal{G}}_M(u,U)\cap \overline{\mathcal{G}}_M(u,U)\quad \text{ and }\quad
\mathcal{A}_M(u,U):=\underline{\mathcal{A}}_M(u,U)\cup\overline{\mathcal{A}}_M(u,U),
$$
where $\overline{\mathcal{G}}_M(u,U)$ and $\overline{\mathcal{A}}_M(u,U)$ are defined similarly using convex paraboloids. Given a function $u\in C(U)$, we define
$$
\underline{\Theta}(u,U)(x):=\inf\{M>0:x\in \underline{\mathcal{G}}_M(u,U)\},\quad \overline{\Theta}(u,U)(x):=\inf\{M>0:x\in \overline{\mathcal{G}}_M(u,U)\}
$$
and
$$
\Theta(u,U)(x):=\sup\{\underline{\Theta}(u,U)(x), \overline{\Theta}(u,U)(x)\}.
$$

The following lemma is an extension of \cite[Proposition 1.1]{CCbook95} to weighted Orlicz spaces which will be used for proving our main theorem; see \cite[Lemma 3.4]{BLO17} for its proof.
\begin{lem}\label{lem13}
    Assume that $\Phi$ is an $N$-function satisfying $\Delta_2\cap \nabla_2$-condition and $w\in A_{i(\Phi)}$. Let $u$ be a continuous function in a bounded domain $U\subset \mathbb{R}^n$. For a number $r>0$, we denote
    $$
    \Theta(u,r)(x):=\Theta(u,U\cap B_r(x))(x) \quad \text{for } x\in U.
    $$
    If $\Theta(u,r)\in L^{\Phi}_w(U)$, then we have $D^2u\in L^{\Phi}_w(U)$ and
    $$
    \|D^2u\|_{L^{\Phi}_w(U)}\le 8\|\Theta(u,r)\|_{L^{\Phi}_w(U)}.
    $$
\end{lem}

\subsection{Main result}

Throughout this paper, unless otherwise specified, by a solution we mean a viscosity solution.
Let $\Omega$ be a bounded domain in $\mathbb{R}^n$ with $n\ge2$.
For a measurable function $f:\Omega\to \mathbb{R}$, we consider fully nonlinear equations in the form
\begin{equation}\label{eq:7}
    F\left(D^2 u, Du, u, x\right)=f \quad \text {in } \Omega,
\end{equation}
where $F=F(X,z,s,x)$ is a Carath\'{e}odory function defined on $S(n)\times\mathbb{R}^n\times\mathbb{R}\times \overline{\Omega}.$
\begin{definition}\label{def1}
    Let $q>\frac{n}{2}$ and assume that $f\in L^{q}_{\text{loc}}(\Omega).$ We say that $u\in C(\Omega)$ is an \emph{$L^q$-viscosity solution} of (\ref{eq:7}) if the following two conditions are satisfied:
    \begin{enumerate}[label=(\roman*)]
    \item(subsolution) for all $\varphi\in W^{2,q}_{\text{loc}}(\Omega),$ whenever $\varepsilon>0$, $\mathcal{O}\subset \Omega$ is open and
    $$F(D^2\varphi(x),D\varphi (x), u(x), x)\le f(x)-\varepsilon \quad \text{a.e. in }\mathcal{O},$$
    $u-\varphi$ cannot attain a local maximum in $\mathcal{O},$
    \item(supersolution) for all $\varphi\in W^{2,q}_{\text{loc}}(\Omega),$ whenever $\varepsilon>0$, $\mathcal{O}\subset \Omega$ is open and
    $$F(D^2\varphi(x),D\varphi(x), u(x),x)\ge f(x)+\varepsilon \quad \text{a.e. in }\mathcal{O},$$
    $u-\varphi$ cannot attain a local minimum in $\mathcal{O}.$
    \end{enumerate}
\end{definition}

\begin{rmk}
    In the above definition, the function $\varphi$ is called a \emph{test function}. We note that the restriction on $q$, namely $q>\frac{n}{2}$, ensures that the test function $\varphi\in W^{2,q}_{\text{loc}}(\Omega)$ is continuous since $W^{2,q}_{\text{loc}}(\Omega)$ is embedded into $C(\Omega).$
\end{rmk}

\begin{rmk}
  Under the assumption that $F$ and $f$ are continuous in all variables, $u\in C(\Omega)$ is said to be a \emph{$C$-viscosity solution} of (\ref{eq:7}) if the test function $\varphi$ belongs to $C^2(\Omega)$ in Definition \ref{def1}.
\end{rmk}
\begin{rmk}
By Lemma~\ref{emb}, if $\Phi\in\Delta_2\cap\nabla_2$ and
$w\in A_{i(\Phi)}$, then $L_w^\Phi(\Omega)$ is continuously
embedded in $L^{\tilde q}(\Omega)$ for some
$1<\tilde q<i(\Phi)$ depending only on $n,\Phi$ and
$[w]_{i(\Phi)}$. Hence, if $|f|^n\in L_w^\Phi(\Omega)$,
then $f\in L^{n\tilde q}(\Omega)$ and the notion of an
$L^{n\tilde q}$-viscosity solution of \eqref{eq:7} is well defined.
Hereafter, we set $\gamma:=n\tilde q$.
\end{rmk}

We employ the \emph{recession} operator $F^{\star}$ associated with the nonlinear operator $F$ which is given by
$$F^{\star}(X,z,s,x):=\lim_{\mu \to 0^+}F_{\mu}(X,z,s,x)$$
assuming its existence for all $(X,z,s,x)\in S(n)\times \mathbb{R}^n \times \mathbb{R}\times \overline\Omega$, where we denote $F_{\mu}(X,z,s,x):=\mu F(\mu^{-1}X,z,s,x)$ for any $\mu>0$. It can be easily checked that $F_{\mu}$ and $F^{\star}$ are uniformly elliptic in $X$ with the same ellipticity constants as $F$.
By the structural condition \eqref{eq:2}, we have
\[
 |\mu F(\mu^{-1}X,z,s,x)
   -\mu F(\mu^{-1}X,0,0,x)|
 \le \mu(\kappa|z|+\nu|s|).
\]
Letting $\mu\to0^+$, we obtain
$F^\star(X,z,s,x)=F^\star(X,0,0,x)$, which implies that
$F^\star$ is independent of $z$ and $s$.
Moreover, for every $t>0$, setting $\sigma=\mu/t$, we have
\[
 F^\star(tX,0,0,x)
 =\lim_{\mu\to0^+}\mu F(\mu^{-1}tX,0,0,x)
 =t\lim_{\sigma\to0^+}\sigma F(\sigma^{-1}X,0,0,x)
 =tF^\star(X,0,0,x),
\]
which shows that $F^\star$ is positively homogeneous
of degree one in $X$.

Now we introduce an important hypothesis on $F^{\star}$ as follows:\\
\noindent\textbf{Assumption A:} We suppose that the recession function $F^{\star}$ associated with the original operator $F$ exists, and $F^{\star}\left(D^2 v, 0,0,x_0\right)=0$ has $C^{1,1}$ interior and flat-boundary estimates with constant $c_{\star}$, that is,
for any $x_0\in\overline\Omega$ and $v_0\in C(\partial B_1)$, there exists a $C$-viscosity solution $v \in C^2\left(B_1\right) \cap C\left(
\overline{B_1}\right)$ of
$$\left\{\begin{aligned}
F^{\star}\left(D^2 v,0,0, x_0\right)&=0  \;\;\text { in } B_1, \\
v&=v_0  \text { on } \partial B_1
\end{aligned}\right.$$
with
$$
\|v\|_{C^{1,1}\left(
\overline{B_{1 / 2}}\right)} \leq c_{\star}\left\|v_0\right\|_{L^{\infty}\left(\partial B_1\right)}
$$
for some universal constant $c_{\star}>0$.
Additionally, for any  $x_0\in\overline\Omega$ and $v_0 \in C(\partial B^+_1),\, v_0=0$ on $B_1\cap\{x_n=0\},$ there exists a $C$-viscosity solution $v\in C^2(B^+_1)\cap C(
\overline{B^+_1})$ of
$$\left\{\begin{aligned}
F^{\star}\left(D^2 v, 0,0,x_0\right)&=0 \;\; \text { in } B^+_1, \\
v&=v_0  \text { on } \partial B^+_1
\end{aligned}\right.$$
with
$$
\|v\|_{C^{1,1}\left(
\overline{B^+_{1 / 2}}\right)} \leq c_{\star}\left\|v_0\right\|_{L^{\infty}\left(\partial B^+_1\right)}
$$
for some universal constant $c_{\star}>0$.
Taking $v_0=0$, we observe that this assumption implies $F^{\star}(0,0,0,\cdot)=0.$
Furthermore, since $F^\star(\cdot,0,0,x_0)$ is uniformly elliptic,
convexity in $X$ yields the interior and flat-boundary estimates
required in Assumption A; see \cite[Chapter~6]{CCbook95} and \cite[Remark~4.4]{Win09}.
Consequently, if $F^\star(\cdot,0,0,x)$ is convex in $X$ for every
$x\in\overline{\Omega}$, Assumption A need not be imposed separately
in Theorem~\ref{thm:main}.

Furthermore,
in order to measure the oscillation of the operator $G=G(X,z,s,x): \,S(n) \times \mathbb{R}^n \times \mathbb{R}\times \overline{\Omega} \to \mathbb{R}$ with respect to the variable $x$, we denote
$$
\beta_{G}(x,y):=\sup_{X\in S(n)\setminus  \left\{0\right\}}\frac{|G(X,0,0,x)-G(X,0,0,y)|}{\|X\|}
$$
for any $x,y\in\overline\Omega$. We then note that $\beta_{F}(x,y)=\beta_{F_{\mu}}(x,y)$ and $\beta_{F^{\star}}(x,y)\le \beta_{F}(x,y)$.

We now state our main result, which establishes existence and
uniqueness for the Dirichlet problem \eqref{eq:1} and gives
a global weighted Orlicz estimate for its solution.
\begin{thm}\label{thm:main}
Assume that $F$ satisfies the structural condition \eqref{eq:2} and
the condition  \eqref{cond:proper}. Assume also that $F$ is continuous in all variables
up to $\overline{\Omega}$ and that $F(0,0,0,x)=0$ for every
$x\in\overline{\Omega}$. Suppose that $F^\star$ exists and
$F^\star(\cdot,0,0,x)$ is convex for every
$x\in\overline{\Omega}$.
Assume that $\Phi$ is an $N$-function satisfying $\Delta_2 \cap \nabla_2$-condition and $w\in A_{i(\Phi)}$.
Assume further that $\partial \Omega \in C^{1,1}, \;f\in L^{\Psi}_w(\Omega)$, where $\Psi(t):=\Phi(t^n).$
Then there exist positive constants $\varepsilon_*$ and
$\delta$, depending only on
$n,\lambda,\Lambda,\kappa,\nu,\Phi,w,c_\star$ and the
$C^{1,1}$ regularity of $\partial\Omega$, such that if
for some constant $K\ge0$ independent of $X$, $x$, $f$ and $u$ we have
\begin{equation}\label{cond:relative}
 |F(X,0,0,x)-F^\star(X,0,0,x)|
 \le \varepsilon_*\|X\|+K
 \quad\text{for all }X\in S(n),\ x\in\overline\Omega,
\end{equation}
and
    \begin{equation}\label{eq:9}
    \left(\fint_{B_r\left(x_0\right)\cap \Omega} \beta_{F^{\star}}\left(x, x_0\right)^n d x\right)^{1 / n} \leq \delta
    \end{equation}
    for $x_0 \in \overline{\Omega}$ and $0<r\le r_0$ with some $r_0>0$, then the problem (\ref{eq:1}) has a unique $L^{\gamma}$-viscosity solution $u\in W^{2,\Psi}_w(\Omega)$ with the estimate
\begin{equation}\label{eq:main}
 \|u\|_{W_w^{2,\Psi}(\Omega)}
 \le c\bigl(\|f\|_{L_w^\Psi(\Omega)}+K\bigr)
\end{equation}
    for some constant $c=c(n,\lambda,\Lambda,\kappa,\nu,\Phi,w,c_{\star}, \partial \Omega, \text{diam}(\Omega),r_0)>0$, where
    $$
\|u\|_{W_w^{2,\Psi}(\Omega)}:=\bigl\||u|^n\bigr\|_{L_w^\Phi(\Omega)}^{1/n}+\bigl\||Du|^n\bigr\|_{L_w^\Phi(\Omega)}^{1/n}+\bigl\||D^2u|^n\bigr\|_{L_w^\Phi(\Omega)}^{1/n}.
    $$
\end{thm}

\begin{rmk}
Condition \eqref{cond:relative} controls the difference between
$F(X,0,0,x)$ and $F^\star(X,0,0,x)$ uniformly in $x$ and
at every Hessian scale. The existence of $F^\star$ alone
does not guarantee such control.
If $K=0$, \eqref{cond:relative} reduces to
\begin{equation}\label{cond:zero-error}
 |F(X,0,0,x)-F^\star(X,0,0,x)|
 \le \varepsilon_*\|X\|
 \quad\text{for all }X\in S(n),\ x\in\overline\Omega,
 \tag{R}
\end{equation}
and \eqref{eq:main} gives the estimate
\[
 \|u\|_{W_w^{2,\Psi}(\Omega)}
 \le c\|f\|_{L_w^\Psi(\Omega)}.
\]

Another sufficient condition for \eqref{cond:relative}
is the following:
for every $\varepsilon>0$, there exists $K_\varepsilon\ge0$,
independent of $X$ and $x$, such that
\begin{equation}\label{cond:uniform-recession}
 |F(X,0,0,x)-F^\star(X,0,0,x)|
 \le\varepsilon\|X\|+K_\varepsilon
 \quad\text{for all }X\in S(n),\
 x\in\overline\Omega.
 \tag{U}
\end{equation}
When the principal part $F(X,0,0,x)$ is independent of $x$,
condition~\eqref{cond:uniform-recession} follows from uniform
ellipticity and the existence of $F^\star$; see
\cite[Lemma~4.1]{PT16}.

Under the remaining assumptions of Theorem~\ref{thm:main},
the same argument shows that problem~\eqref{eq:1}
has a unique $L^\gamma$-viscosity solution
$u\in W_w^{2,\Psi}(\Omega)$ satisfying
\begin{equation}\label{eq:main-U}
 \|u\|_{W_w^{2,\Psi}(\Omega)}
 \le c\bigl(\|f\|_{L_w^\Psi(\Omega)}+K\bigr).
\end{equation}
Here $K=K_{\varepsilon_*}$ is provided by \eqref{cond:uniform-recession}, where
$\varepsilon_*>0$ is chosen sufficiently small depending
only on the parameters listed for $c$ in that theorem.
The constant $K$ may also depend on $F$ through  \eqref{cond:uniform-recession},
but is independent of $f$ and $u$.

Indeed, the local estimates with the additional term $K$
follow from Remark~\ref{rmk:local-uniform-recession}.
The boundary coordinate transformations in the proof of
Theorem~\ref{thm:main} multiply the coefficient
$\varepsilon_*$ by a uniformly bounded factor.
Choosing $\varepsilon_*$ sufficiently small before applying
\eqref{cond:uniform-recession}, we may therefore use the same
$K=K_{\varepsilon_*}$ in all boundary neighborhoods and
interior balls.
The covering argument and the ABP maximum principle then
give \eqref{eq:main-U}. The approximation and comparison
arguments in that proof also yield existence and uniqueness,
since $K$ is independent of the approximating data.
\end{rmk}

\begin{rmk}
Taking $w\equiv1$ and $\Phi(t)=t^{p/n}$ with $n<p<\infty$
in Theorem~\ref{thm:main}, we obtain the unweighted case.
Indeed, $\Psi(t)=t^p$ and
$W_w^{2,\Psi}(\Omega)=W^{2,p}(\Omega)$.
Under the corresponding assumptions, problem~\eqref{eq:1}
has a unique $L^p$-viscosity solution
$u\in W^{2,p}(\Omega)$ satisfying
\[
 \|u\|_{W^{2,p}(\Omega)}
 \le c\bigl(\|f\|_{L^p(\Omega)}+K\bigr).
\]

Since $\gamma=n\tilde q<p$, the solution given by
Theorem~\ref{thm:main} is also an $L^p$-viscosity solution.
As $u\in W^{2,p}(\Omega)$, it is a strong solution by
\cite[Corollary~3.7]{CCKS96}; uniqueness among all
$L^p$-viscosity solutions with the same boundary data
then follows from Lemma~\ref{lem:com}.
\end{rmk}

\section{Local weighted Orlicz estimates}\label{sec:local}

This section is devoted to deriving local weighted Orlicz
estimates in the interior and up to the boundary.
Such estimates play a key role in the subsequent derivation of the global weighted Orlicz estimates for \eqref{eq:1}. From now on, the letter $c$ denotes a positive universal constant that may vary at each appearance unless otherwise specified.
Theorems~\ref{thm111} and \ref{thm2} treat the case
$K=0$ in \eqref{cond:relative}.
The extension to $K\ge0$ is given in
Remark~\ref{rmk:local-uniform-recession}.

We first state the interior weighted Orlicz estimates
for \eqref{eq:1}.

\begin{thm} \label{thm111}
    Assume that $\Phi$ is an $N$-function satisfying $\Delta_2 \cap \nabla_2$-condition and $w \in A_{i(\Phi)}$.
Let $u$ be a bounded $L^n$-viscosity solution to
    \begin{equation*}
    F(D^2u,Du,u,x)=f(x)\quad \text{in} \; B_1.
    \end{equation*}
Suppose that $F^{\star}$ exists and $F^{\star}\left(D^2 v,0,0, x_0\right)=0$
    has $C^{1,1}$ interior estimates with constant $c_{\star}$ for any $x_0 \in B_1$. Assume further that $f \in L_w^{\Psi}\left(B_1\right)$ with $\Psi(t):=\Phi\left(t^n\right)$.
Then there exist positive constants $\varepsilon_*$ and
$\delta$, depending only on $n,\lambda,\Lambda,\Phi,w,c_\star$,
such that if
\[
 |F(X,0,0,x)-F^\star(X,0,0,x)|
 \le\varepsilon_*\|X\|
 \quad\text{for all }X\in S(n),\ x\in B_1,
\]
and
    $$
    \left(\fint_{B_r\left(x_0\right)} \beta_{F^{\star}}\left(x, x_0\right)^n d x\right)^{1 / n} \leq \delta
    $$
    holds for any ball $B_r\left(x_0\right) \subset B_1$ with $r>0$,
then we have  $u\in W_w^{2,\Psi}(B_{1/2})$ with the estimate
\[
 \|u\|_{W_w^{2,\Psi}(B_{1/2})}
 \le c\big(
 \|f\|_{L_w^\Psi(B_1)}
 +\|u\|_{L^\infty(B_1)}
 \big)
\]
    for some constant $c=c\left(n, \lambda, \Lambda,\kappa,\nu, \Phi, w, c_{\star}\right)>0$.
\end{thm}

We next state the corresponding weighted Orlicz estimates
up to the flat boundary.

\begin{thm}\label{thm2}
    Assume that $\Phi$ is an $N$-function satisfying $\Delta_2 \cap \nabla_2$-condition and $w \in A_{i(\Phi)}$.
    Let
$u\in C(B_1^+\cup(B_1\cap\{x_n=0\}))$
be a bounded $L^n$-viscosity solution to
\[
    \left\{\begin{aligned}
    F\left(D^2 u,Du,u, x\right) & = f \quad\;\text { in } B^{+}_1, \\
    u & =0 \quad\;\text { on } B_1\cap\{x_n=0\}.
    \end{aligned}\right.
    \]
Suppose that $F^{\star}$ exists and $F^{\star}\left(D^2 v, 0,0,x_0\right)=0$
has $C^{1,1}$ interior and flat-boundary estimates with constant $c_{\star}$ for every  $x_0\in\overline{B^+_1}$.
Assume further that $f \in L_w^{\Psi}\big(B^+_1\big)$ with $\Psi(t):=\Phi\left(t^n\right)$.
Then there exist positive constants $\varepsilon_*$ and
$\delta$, depending only on $n,\lambda,\Lambda,\Phi,w,c_\star$,
such that if
\[
 |F(X,0,0,x)-F^\star(X,0,0,x)|
 \le\varepsilon_*\|X\|
 \quad\text{for all }X\in S(n),\ x\in\overline{B_1^+},
\]
and
\begin{equation}\label{eq:13}
    \left(\fint_{B_r\left(x_0\right)\cap B^+_1} \beta_{F^{\star}}\left(x, x_0\right)^n d x\right)^{1 / n} \leq \delta
    \end{equation}
holds for $x_0\in\overline{B^+_1}$ and $0<r\le r_0$ with some $r_0>0$,
then we have  $u\in W_w^{2,\Psi}\big(B^+_{1/2}\big)$ with the estimate
\begin{equation}\label{est:W2psi_boundary}
 \|u\|_{W_w^{2,\Psi}(B^+_{1/2})}
 \le c\big(
 \|f\|_{L_w^\Psi(B^+_1)}
 +\|u\|_{L^\infty(B^+_1)}
 \big)
\end{equation}
for some constant $c=c\left(n, \lambda, \Lambda, \kappa, \nu,\Phi, w, c_{\star},r_0\right)>0$.
\end{thm}

Since the interior and boundary cases follow essentially
the same argument, we prove only Theorem~\ref{thm2}.
Theorem~\ref{thm111} follows by using the interior estimates
in place of the boundary estimates; see also
\cite[Theorem~6.2]{Lee19}.

To prove Theorem~\ref{thm2}, we first establish some technical lemmas.
The following interpolation estimate will control the gradient after the Hessian estimate has been proved.

\begin{lem}\label{lem:interpolation}
Let $\Phi,w,\Psi$ be as in Theorem~\ref{thm2}, and let $V$ be a
ball, a half-ball, or a bounded $C^{1,1}$ domain. If $u$ is bounded and its distributional Hessian $D^2u\in L_w^\Psi(V)$, then
$Du\in L_w^\Psi(V)$ and, for every $\tau>0$,
\begin{equation}\label{est:gradient}
 \|Du\|_{L_w^\Psi(V)}
 \leq \tau\|D^2u\|_{L_w^\Psi(V)}+c_\tau\|u\|_{L^\infty(V)},
\end{equation}
where the constant $c_\tau$ depends on $V,\Phi,w$ and $\tau$. The corresponding local
estimate holds on concentric balls or half-balls of smaller radius.
\end{lem}

\begin{proof}
Since $D^2 u \in L_w^\Psi(V)$, Lemma~\ref{emb} yields $D^2u\in L^\gamma(V)$ where $\gamma=n\tilde q>n$.
Applying \cite[Proposition 2.10(i)]{AG} to each distribution
$D_i u$, we obtain $D_i u\in W^{1,\gamma}(V)$.
Since $u$ is bounded, it follows that $u\in W^{2,\gamma}(V)$.
Thus the following segment calculation
is justified by ordinary Sobolev approximation.

At each sufficiently small fixed $r>0$, choose a finite
open cover $\{O_j\}$ of $\overline V$ such that the sets
$U_j:=O_j\cap V$ have diameter comparable to $r$ and each
$U_j$ is star-shaped with respect to a ball $B_j\subset U_j$
of radius comparable to $r$.
Such a cover has uniform constants on a $C^{1,1}$ domain,
and also on balls and half-balls.

For each $j$, choose a nonnegative function
$\zeta_j\in C_c^\infty(B_j)$ such that
$\int_{B_j}\zeta_j\,dy=1$,
$\|\zeta_j\|_{L^\infty(B_j)}\leq cr^{-n}$, and
$\|D\zeta_j\|_{L^1(B_j)}\leq cr^{-1}$.
Fix $x\in U_j$. Since $U_j$ is star-shaped with respect to $B_j$,
the segment joining $x$ to any $y\in B_j$ lies in $U_j$.
Averaging the fundamental theorem of calculus
along these segments gives
\[
 D_i u(x)
 =\int_{B_j}\zeta_j(y)D_i u(y)\,dy
  -\int_{B_j}\zeta_j(y)\int_0^1
     DD_i u(x+t(y-x))\cdot(y-x)\,dt\,dy.
\]
Here, integration by parts yields
\[
 \bigg|\int_{B_j}\zeta_j D_i u\,dy\bigg|
 =\bigg|\int_{B_j}uD_i\zeta_j\,dy\bigg|
 \le cr^{-1}\|u\|_{L^\infty(V)}.
\]
For the second term, the change of variables $z=x+t(y-x)$,
together with $|y-x|\leq cr$, yields
\[\begin{split}
 &\bigg|
 \int_{B_j}\zeta_j(y)\int_0^1
 DD_i u(x+t(y-x))\cdot(y-x)\,dt\,dy
 \bigg|\\
 &\le c\int_{V\cap B_{cr}(x)}\frac{|D^2u(z)|}{|x-z|^{n-1}}\,dz\le cr\,\mathcal M(|D^2u|\chi_V)(x).
\end{split}\]
Since the sets $U_j$ cover $V$ and the constants are uniform,
we obtain, for almost every $x\in V$,
\begin{equation}\label{eq:16}
 |Du(x)|\leq cr\,\mathcal M(|D^2u|\chi_V)(x)
                  +cr^{-1}\|u\|_{L^\infty(V)}.
\end{equation}

Since $i(\Psi)=ni(\Phi)$, we have $w\in A_{i(\Psi)}$. Then
Lemma~\ref{lem11} applied to $\Psi$ yields
\[
 \|\mathcal M(|D^2u|\chi_V)\|_{L_w^\Psi(V)}
 \le c\|D^2u\|_{L_w^\Psi(V)}.
\]
 Taking the Luxemburg norm in \eqref{eq:16}, we therefore obtain
\[
 \|Du\|_{L_w^\Psi(V)}
 \le c_0 r\|D^2u\|_{L_w^\Psi(V)}
      +c_0 r^{-1}\|1\|_{L_w^\Psi(V)}\|u\|_{L^\infty(V)},
\]
where $c_0$ is independent of $r$ and $u$.
Given $\tau>0$, choose $r>0$ sufficiently small so that
$c_0 r\leq\tau$.
Setting $c_\tau:=c_0 r^{-1}\|1\|_{L_w^\Psi(V)}$
proves \eqref{est:gradient}.

For the local cases, let $0<r_1<r_2$ and take
$V=B_{r_2}(x_0)$ and $V'=B_{r_1}(x_0)$, or
$V=B_{r_2}^+(x_0)$ and $V'=B_{r_1}^+(x_0)$ with $x_0$ on the flat boundary.
Applying \eqref{est:gradient} on $V$ and restricting its left-hand side
to $V'$ gives
\[
 \|Du\|_{L_w^\Psi(V')}
 \leq\tau\|D^2u\|_{L_w^\Psi(V)}
              +c_\tau\|u\|_{L^\infty(V)}.
\]
This proves the desired estimate on concentric balls or half-balls
of smaller radius.
\end{proof}

We first establish an interior contact-set estimate. We then prove the approximation and dyadic implication needed for the weighted argument, following \cite{daR19,Lee19,Win09}.

For simplicity, we write
$\mathcal P^\pm:=\mathcal P^\pm_{\lambda,\Lambda/n}$ in what follows.

\begin{lem}[Interior contact-set estimate]\label{lem:interior-contact}
Let $v\in C( \overline{B_r(z)})$, $g\in L^n(B_r(z))$, $g\geq0$, and suppose that $v$ satisfies
\[
 \mathcal P^-(D^2v)-\vartheta|Dv|\leq g,\qquad
 \mathcal P^+(D^2v)+\vartheta|Dv|\geq-g  \quad  \text{  in $B_r(z)$ }
\]
in the $L^n$-viscosity sense, where $0<r\leq1$ and $0\leq \vartheta\leq1$.
Then, for every $t>0$,
\[
 |\mathcal A_t(v,B_r(z))\cap B_{r/2}(z)|
 \le c r^n t^{-\sigma}\left(r^{-2}\|v\|_{L^\infty(B_r(z))}
                         +r^{-1}\|g\|_{L^n(B_r(z))} \right)^\sigma,
\]
where the constants $c,\sigma>0$ depend only on $n,\lambda$ and $\Lambda$.
\end{lem}
\begin{proof}
We first assume that $g\in C(\overline{B_1})$ and prove the estimate
\begin{equation}\label{eq:S1}
 |\underline{\mathcal A}_t(v,B_1)\cap B_{1/2}|
 \leq c t^{-\sigma} \left(\|v\|_{L^\infty(B_1)}
                         +\|g\|_{L^n(B_1)}\right)^\sigma
\end{equation}
for every $t>0$.
Set
\(
 H:=\|v\|_{L^\infty(B_1)}+\|g\|_{L^n(B_1)}.
\)
If $H=0$, then $v\equiv0$ in $B_1$, so
$\underline{\mathcal A}_t(v,B_1)=\varnothing$
and \eqref{eq:S1} is immediate.
Hence we may assume $H>0$.

Choose a fixed constant $a\geq\max\{16,\varepsilon_1^{-1}\}$, where
$\varepsilon_1$ is the constant in \cite[Lemma 3.3]{LiLi18},
and define
\(
 \tilde v:=\frac{v}{aH} \) and
\( \tilde g:=\frac{g}{aH}.
\)
Then $\operatorname{osc}_{B_1}\tilde v\leq1/8$ and
$\|\tilde g\|_{L^n(B_1)}\le \varepsilon_1$.
Since $0\le \vartheta\le 1$ and $g\geq0$,
we have
\[
 \mathcal P^-(D^2\widetilde v)-|D\widetilde v|
 \leq
 \mathcal P^-(D^2\widetilde v)-\vartheta|D\widetilde v|
 \leq\widetilde g.
\]
Thus \cite[Corollary 3.1, with $\gamma=0$]{LiLi18} gives
\[
 |B_1\setminus T^-_{M^k}(\widetilde v)|
 \leq c\mu^k,\qquad k=0,1,2,\ldots,
\]
where $M>1$ and $\mu\in(0,1)$ depend only on $n,\lambda,\Lambda$.
Here $T^-_s$ denotes the lower contact set with vertices
restricted to $\overline{B_1}$, as defined in \cite{LiLi18}.

For $s\geq1$, choose $k\geq0$ such that $M^k\leq s<M^{k+1}$.
Then
\(
 T^-_{M^k}(\widetilde v)\cap B_{1/2}
 \subset T^-_s(\widetilde v)\cap B_{1/2}
 \subset\underline{\mathcal G}_s(\widetilde v,B_1),
\) and so
we obtain
\[
 |\underline{\mathcal A}_s(\widetilde v,B_1)\cap B_{1/2}|
 \leq c\mu^k
 \leq cM^\sigma s^{-\sigma},
\]
where $\sigma:=-\log\mu/\log M>0$.
For $0<s<1$, note that $s^{-\sigma} >1$ and so
\[
 |\underline{\mathcal A}_s(\widetilde v,B_1)\cap B_{1/2}|
 \le |B_{1/2}| \le c \le c s^{-\sigma}.
\]
Since
\(
 \underline{\mathcal A}_t(v,B_1)
 =
 \underline{\mathcal A}_{t/(aH)}(\widetilde v,B_1),
\)
taking $s=t/(aH)$,
we conclude \eqref{eq:S1}.

Now let $g\in L^n(B_1)$. We choose nonnegative $g_k\in C(\overline{B_1})$ with
$\|g_k-g\|_{L^n(B_1)}\to0$. By \cite{CCKS96} (see also the proof of
Proposition~1.8 in \cite{Win09}), there exist
$\psi_k\in W^{2,n}_{\rm loc}(B_1)\cap C(\overline{B_1})$ such that
\[
 \begin{cases}
 \mathcal P^+(D^2\psi_k)+\vartheta|D\psi_k|
                      \leq-|g-g_k|&\text{a.e. in }B_1,\\
 \psi_k=0&\text{on }\partial B_1,
 \end{cases}
 \]
 with
 \(
 \|\psi_k\|_{L^\infty(B_1)}\le c\|g-g_k\|_{L^n(B_1)}\rightarrow0.
\)
Set $v_k=v+\psi_k$.
If $\phi\in W^{2,n}_{\rm loc}(B_1)$ touches $v_k$
from below at $x_0$, then $\phi-\psi_k$ touches $v$
from below at $x_0$. Moreover, almost everywhere,
\[ \begin{split}
& \mathcal P^-(D^2 \phi)-\vartheta|D \phi| -g_k\\
  & \le \big(\mathcal P^-(D^2(\phi-\psi_k))- \vartheta|D(\phi-\psi_k)| \big)+\big(\mathcal P^+(D^2 \psi_k) +\vartheta|D\psi_k|\big) -g_k\\
   &\le
      \big(\mathcal P^-(D^2(\phi-\psi_k))- \vartheta|D(\phi-\psi_k)| -g \big)+\big(\mathcal P^+(D^2 \psi_k) +\vartheta|D\psi_k|+|g-g_k|\big) \\
      &\le
      \mathcal P^-(D^2(\phi-\psi_k))- \vartheta|D(\phi-\psi_k)| -g.
\end{split}\]
Taking the essential lower limit as $x\to x_0$ and using the definition of  $v$, we obtain
\[
 \operatorname*{ess\,liminf}_{x\to x_0}
 \bigl(\mathcal P^-(D^2\phi(x))
       -\vartheta|D\phi(x)|-g_k(x)\bigr)\leq0.
\]
Thus
\(
 \mathcal P^-(D^2v_k)-\vartheta|Dv_k|\leq g_k\)
in the $L^n$-viscosity sense.

Since $g_k$ is continuous, \eqref{eq:S1} holds for $v_k$.
At $x_k\in\underline{\mathcal G}_t(v_k,B_1)\cap \overline{B_{1/2}}$, the supporting slope $p_k$ satisfies
\begin{equation}\label{ineq:contact}
 v_k(y)\geq v_k(x_k)+p_k\cdot(y-x_k)-\frac t2|y-x_k|^2
 \end{equation}
 for $ y\in B_1$ and hence, by using this inequality at $y=x_k\pm\frac14e_i$, we obtain
 \begin{equation}\label{bdd:slope}
 |p_k|\le c \big(t+\sup_k\|v_k\|_\infty\big).
\end{equation}

Set \(
 \Gamma_k:=\underline{\mathcal G}_t(v_k,B_1)\cap \overline{B_{1/2}} \)
 and
 \(  \Gamma:=\underline{\mathcal G}_t(v,B_1)\cap \overline{B_{1/2}}.
\)
Suppose that $x_{k_j}\in \Gamma_{k_j}$ and $x_{k_j}\to x$.
Then $x\in \overline{B_{1/2}}$, and the slope bound \eqref{bdd:slope} allows us to pass to
a further subsequence such that $p_{k_j}\to p$.
Since $v_k\to v$ uniformly and $v$ is continuous,
$v_{k_j}(x_{k_j})\to v(x)$.
Passing to the limit in the inequality \eqref{ineq:contact} yields
\[
 v(y)\geq v(x)+p\cdot(y-x)-\frac t2|y-x|^2
\]
for $y\in B_1$ and hence, $x\in\Gamma$.
In particular, every $x\in \overline{B_{1/2}}\setminus\Gamma$ lies outside
$\Gamma_k$ for all sufficiently large $k$,
which implies
\[
 \chi_{ \overline{B_{1/2}} \setminus\Gamma}
 \leq\liminf_{k\to\infty}\chi_{  \overline{B_{1/2}} \setminus\Gamma_k}.
\]
By Fatou's lemma, we obtain
\[\begin{split}
 |\overline{B_{1/2}}\setminus\Gamma|
 = \int_{\overline{B_{1/2}}} \chi_{\overline{B_{1/2}}\setminus\Gamma} \,dx
 &\le \int_{\overline{B_{1/2}}} \liminf_{k\to\infty}\chi_{  \overline{B_{1/2}} \setminus\Gamma_k}\,dx\\
 & \le
 \liminf_{k\to\infty} \int_{\overline{B_{1/2}}} \chi_{  \overline{B_{1/2}} \setminus\Gamma_k}\,dx = \liminf_{k\to\infty}   | \overline{B_{1/2}}  \setminus\Gamma_k|.
\end{split}\]
Since $\|v_k-v\|_\infty\to0$ and
$\|g_k-g\|_{L^n(B_1)}\to0$, passing to the limit in the estimate \eqref{eq:S1} with $v_k$ and $g_k$
 gives
 \[
 |\underline{\mathcal A}_t(v,B_1)\cap B_{1/2}|
 \le c t^{-\sigma} \left(\|v\|_{L^\infty(B_1)}
                         +\|g\|_{L^n(B_1)}\right)^\sigma.
\]

Applying the same argument to $-v$ and using
\(
 \mathcal A_t(v,B_1)
 =\underline{\mathcal A}_t(v,B_1)
       \cup\underline{\mathcal A}_t(-v,B_1),
\)
we obtain
\begin{equation}\label{est:unitball}
|\mathcal A_t(v,B_1)\cap B_{1/2}|
 \le c t^{-\sigma} \left(\|v\|_{L^\infty(B_1)}
                         +\|g\|_{L^n(B_1)}\right)^\sigma.
\end{equation}

Finally, defining
$ \tilde v(y)=r^{-2}v(z+ry),
 \tilde g(y)=g(z+ry)$ and $\tilde\vartheta=r\vartheta\le1$, we observe that
\[
 \mathcal P^-(D^2\tilde v)-\tilde\vartheta|D\tilde v|\le \tilde g,\qquad
 \mathcal P^+(D^2\tilde v)+\tilde\vartheta|D\tilde v|\ge- \tilde g \quad  \text{  in $B_1$ }
 \]
 in the $L^n$-viscosity sense, and note that
 $\|\tilde v\|_{L^\infty(B_1)}=r^{-2}\|v\|_{L^\infty(B_r(z))}$, $\|\tilde g\|_{L^n(B_1)}=r^{-1}\|g\|_{L^n(B_r(z))}$, and $ |\mathcal A_t(v,B_r(z))\cap B_{r/2}(z)|
 =r^n|\mathcal A_t(\tilde v,B_1)\cap B_{1/2}|$.
Therefore, the result follows from \eqref{est:unitball}.
\end{proof}

We first derive the approximation estimate, using the direct
boundary comparison argument of \cite[Proposition 2.13]{Win09}.

\begin{lem}[Approximation lemma]\label{lem:approximation}
Let $u\in C(B^+_{8\sqrt n}\cup(B_{8\sqrt n}\cap\{x_n=0\}))$
be an $L^n$-viscosity solution of
\[
 \begin{cases}
 G(D^2u,Du,u,x)=f&\text{in }B^+_{8\sqrt n},\\
 u=0&\text{on }B_{8\sqrt n}\cap\{x_n=0\},
 \end{cases}
\]
with $\|u\|_{L^\infty(B^+_{8\sqrt n})}\leq1$.
Suppose that $F^\star$ exists and that
$F^\star(D^2v,0,0,0)=0$ has the interior and flat-boundary
estimates of Assumption A with constant $c_\star$.
For any $\varepsilon>0$, there exists a small
$\delta=\delta(n,\lambda,\Lambda,c_\star,\varepsilon) \in (0,1)$
such that if $G$ satisfies \eqref{eq:2} with
$0\leq\kappa_G,\nu_G\leq\delta$ and
\[
 |G(X,0,0,x)-F^\star(X,0,0,x)|
       \leq\delta(1+\|X\|)
 \quad\text{for all }X\in S(n)\text{ and a.e. }x\in B^+_{8\sqrt n},
\]
and
\begin{equation}\label{bdd:small}
 \|f\|_{L^n(B^+_{8\sqrt n})}\leq\delta,
 \qquad
 \|\beta_{F^\star}(\cdot,0)\|_{L^n(B^+_{7\sqrt n})}
 \leq\delta,
\end{equation}
then the solution $h\in C^2(B^+_{7\sqrt n})
\cap C(\overline{B^+_{7\sqrt n}})$ of
\begin{equation}\label{pb:frozen}
 \begin{cases}
 F^\star(D^2h,0,0,0)=0&\text{in }B^+_{7\sqrt n},\\
 h=u&\text{on }\partial B^+_{7\sqrt n}
 \end{cases}
\end{equation}
satisfies
\begin{equation}\label{bdd:h1}
 \|h\|_{C^{1,1}(\overline{B^+_{6\sqrt n}})}\le c
\end{equation}
and
\[
 \|u-h\|_{L^\infty(B^+_{6\sqrt n})}
 +\|f-G(D^2h,Dh,h,\cdot)\|_{L^n(B^+_{6\sqrt n})} \le\varepsilon,
\]
where $c=c(n,c_\star)>0$ is independent of $\varepsilon$.
\end{lem}

\begin{proof}
By Assumption A and Lemma~\ref{lem:com},
the problem \eqref{pb:frozen} has a unique solution $h$.
From the maximum principle (see, for example,
\cite[Proposition~2.12]{CCKS96})
and the estimates of Assumption A, we obtain
\begin{equation}\label{bdd:h}
 \|h\|_{L^\infty(B^+_{7\sqrt n})}\le  \|u\|_{L^\infty(\partial B^+_{7\sqrt n})} \le 1,
 \qquad
 \|h\|_{C^{1,1}(\overline{B^+_{6\sqrt n}})}\leq c.
\end{equation}
Since $F^\star(0,0,0,x)=0$, the approximation assumption with
$X=0$ gives $|G(0,0,0,x)|\le\delta$ for a.e. $x\in B^+_{8\sqrt n}$.
As $\nu_G\le\delta$ and $\|u\|_{L^\infty(B^+_{8\sqrt n})}\le1$,
we have $|G(0,0,u(x),x)|\le2\delta$ a.e. in $B^+_{8\sqrt n}$.
Thus, by \eqref{eq:2}, $u$ satisfies
\[
 \begin{aligned}
 \mathcal P^-_{\lambda,\Lambda/n}(D^2u)-\delta|Du|
     &\le |f|+2\delta,\\
 \mathcal P^+_{\lambda,\Lambda/n}(D^2u)+\delta|Du|
     &\ge -|f|-2\delta
 \end{aligned}
\]
in the $L^n$-viscosity sense in $B^+_{8\sqrt n}$.
Applying the boundary H\"older estimate \cite[Theorem 1.10]{Win09} first to $u$ and then to $h$ with boundary data $u$, we have
\begin{equation}\label{es:holder}
 \|u\|_{C^\alpha(\overline{B^+_{7\sqrt n}})}
 +\|h\|_{C^\alpha(\overline{B^+_{7\sqrt n}})}\le c
\end{equation}
for some $\alpha\in(0,1)$. Here the half-ball satisfies the uniform exterior cone condition
required for this boundary estimate.

Let $0<\tau<1/2$.
Since $u-h=0$ on $\partial B^+_{7\sqrt n}$, the estimate \eqref{es:holder}
and the rescaled interior and flat-boundary estimates of
Assumption A yield
\(
 \|u-h\|_{L^\infty(\partial B^+_{7\sqrt n-\tau})}\le c \tau^\alpha
 \) and
 \(
  \|h\|_{C^{1,1}(\overline{B^+_{7\sqrt n-\tau}})}\le c \tau^{-2}.
\)

Set $g:=|f-G(D^2h,Dh,h,\cdot)|+\delta|u-h|$ on $B^+_{7\sqrt n-\tau}$.
Using $\|u-h\|_{L^\infty(B^+_{7\sqrt n})}\leq2$, we derive
\[
 g\leq |f|+\delta(1+\|D^2h\|+|Dh|+|h|)
                  +\beta_{F^\star}(x,0)\|D^2h\|+2\delta,
                  \]
                  and so
                  \[
 \|g\|_{L^n(B^+_{7\sqrt n-\tau})}
 \leq\|f\|_{L^n(B^+_{8\sqrt n})}
        +c \tau^{-2}\bigl(\delta+\|\beta_{F^\star}(\cdot,0)\|_{L^n(B^+_{7\sqrt n})}\bigr)
 \leq c \delta \tau^{-2}.
\]

If $\phi$ touches $u-h$ from below (above), then $\phi+h$
touches $u$ from below (above). Testing the corresponding
viscosity inequality for $u$ and using \eqref{eq:2}, we obtain
\[
 \mathcal P^-(D^2(u-h))-\delta|D(u-h)|\le g,
 \quad
 \mathcal P^+(D^2(u-h))+\delta|D(u-h)|\ge -g
 \quad\text{in }B^+_{7\sqrt n-\tau}
\]
in the $L^n$-viscosity sense.
Applying the ABP estimate
\cite[Proposition 3.3]{CCKS96} to $u-h$ and $-(u-h)$, we discover
\[
 \begin{aligned}
 \|u-h\|_{L^\infty(B^+_{6\sqrt n})}
 &\le \|u-h\|_{L^\infty(B^+_{7\sqrt n-\tau})}\\
 &\le \|u-h\|_{L^\infty(\partial B^+_{7\sqrt n-\tau})}+c\|g\|_{L^n(B^+_{7\sqrt n-\tau})}
 \le c(\tau^\alpha+\delta \tau^{-2}).
 \end{aligned}
\]
Taking $\delta<2^{-(\alpha+2)}$, we choose
$\tau=\delta^{1/(\alpha+2)}$ and obtain
\(
 \|u-h\|_{L^\infty(B^+_{6\sqrt n})}
 \leq c\delta^{\alpha/(\alpha+2)}.
\)
On the other hand, using \eqref{eq:2}, \eqref{bdd:small} and \eqref{bdd:h},
we have \(
 \|f-G(D^2h,Dh,h,\cdot)\|_{L^n(B^+_{6\sqrt n})}  \le c\delta.
\)
Indeed, since $F^\star(D^2h,0,0,0)=0$,
the structural condition and the approximation assumption yield
\[
 \begin{aligned}
 |G(D^2h,Dh,h,x)|
 &\le |G(D^2h,Dh,h,x)-G(D^2h,0,0,x)|\\
 &\quad+|G(D^2h,0,0,x)-F^\star(D^2h,0,0,x)|\\
 &\quad+|F^\star(D^2h,0,0,x)-F^\star(D^2h,0,0,0)|\\
 &\le \kappa_G|Dh|+\nu_G|h|
       +\delta(1+\|D^2h\|)
       +\beta_{F^\star}(x,0)\|D^2h\|.
 \end{aligned}
\]
Consequently, using $\kappa_G,\nu_G\le\delta$,
\eqref{bdd:small} and \eqref{bdd:h}, we obtain
\[
 \|f-G(D^2h,Dh,h,\cdot)\|_{L^n(B^+_{6\sqrt n})}\le \|f\|_{L^n(B^+_{6\sqrt n})}
 +c\delta
 +c\|\beta_{F^\star}(\cdot,0)\|_{L^n(B^+_{6\sqrt n})}
 \le c\delta.
\]

Choosing $\delta$ sufficiently small so that
\(
 \delta<2^{-(\alpha+2)}
 \) and \(
 c\big(\delta^{\alpha/(\alpha+2)}+\delta\big)
 \le \varepsilon
\)
completes the proof.
\end{proof}

\begin{rmk}\label{rmk:interior_approximation}
The interior version of Lemma~\ref{lem:approximation}
follows by the same argument, replacing
$B^+_{8\sqrt n}\supset B^+_{7\sqrt n}\supset B^+_{6\sqrt n}$
with
$B_{4\sqrt n}\supset B_{3\sqrt n}\supset B_{2\sqrt n}$.
In this case, we consider the frozen comparison problem
in $B_{3\sqrt n}$, and the approximation and interior
$C^{1,1}$ estimates hold on $B_{2\sqrt n}$, under the
corresponding smallness assumptions.

We further note that the same argument applies when
the flat-boundary data are affine with a fixed $C^1$ bound.
Indeed, suppose that
\[
 u(x',0)=\alpha+b\cdot x',
 \qquad
 \|u(\cdot,0)\|_{C^1(B'_{8\sqrt n})}\le c_b,
\]
where $B'_r:=\{x'\in\mathbb R^{n-1}:|x'|<r\}$ and $c_b>0$ is fixed.
Setting $L(x):=\alpha+b\cdot x'$,
we consider the solution $h$ of \eqref{pb:frozen}.
Since $D^2L=0$, we have that
\[
 \begin{cases}
 F^\star(D^2(h-L),0,0,0)=0
     &\text{in }B^+_{7\sqrt n},\\
 h-L=u-L&\text{on }\partial B^+_{7\sqrt n}.
 \end{cases}
\]
In particular, $h-L=0$ on the flat boundary $B_{7\sqrt n} \cap \{x_n=0\}.$
Then the estimates of Assumption A, together with
$\|L\|_{C^1(\overline{B^+_{7\sqrt n}})}\le c(n)c_b$, yield
\[
 \|h\|_{C^{1,1}(\overline{B^+_{6\sqrt n}})}
 \le c(n,c_\star)(1+c_b).
\]
Using $u-h=(u-L)-(h-L)$ and the same argument as in
the proof of Lemma~\ref{lem:approximation}, we obtain
the same approximation estimate, where the constants
and the choice of $\delta$ depend additionally on $c_b$.
\end{rmk}

\begin{lem}[Contact-set density estimate]
\label{lem:one-step-contact}
Let
\(
 u\in C\bigl(B^+_{8\sqrt n}
       \cup(B_{8\sqrt n}\cap\{x_n=0\})\bigr)
\)
be an $L^n$-viscosity solution of
\[
 \begin{cases}
 G(D^2u,Du,u,x)=f
     &\text{in }B^+_{8\sqrt n},\\
 u=0
     &\text{on }B_{8\sqrt n}\cap\{x_n=0\},
 \end{cases}
\]
with
\(
 \|u\|_{L^\infty(B^+_{8\sqrt n})}\le1.
\)
Suppose that $F^\star$ exists and that Assumption A holds
for the frozen equation $F^\star(D^2v,0,0,0)=0$
with constant $c_\star$.
For any $\varepsilon\in(0,1)$, there exist
$M_0=M_0(n,c_\star)>1$ and
$\delta=\delta(n,\lambda,\Lambda,c_\star,\varepsilon)\in(0,1)$
such that, if $G$ satisfies \eqref{eq:2} with
\(
 0\le\kappa_G,\nu_G\le\delta,
\)
and
\[
 |G(X,0,0,x)-F^\star(X,0,0,x)|
 \le\delta(1+\|X\|)
\]
for all $X\in S(n)$ and almost every
$x\in B^+_{8\sqrt n}$, together with
\[
 \|f\|_{L^n(B^+_{8\sqrt n})}\le\delta,
 \qquad
 \|\beta_{F^\star}(\cdot,0)\|_{L^n(B^+_{7\sqrt n})}
 \le\delta,
\]
then
\begin{equation}\label{est:contact}
 |\mathcal A_{M_0}(u,B^+_{8\sqrt n})
       \cap(Q^{n-1}_1\times(0,1))|
 \le\varepsilon.
\end{equation}
\end{lem}

\begin{proof}
Fix $\varepsilon\in(0,1)$. Using
Lemma~\ref{lem:approximation}, we follow the contact-set
argument of \cite[Lemma 7.10]{CCbook95} in the flat-boundary
setting with lower-order terms; see also
\cite[Lemmas 4.3--4.5]{Lee19} and
\cite[Lemmas 2.14--2.15]{Win09}.

Consider the solution $h$ of the problem \eqref{pb:frozen}. We note that
$\|\beta_{F^\star}(\cdot,0)\|_{L^n(B^+_{7\sqrt n})}\leq c(n)\delta$.
Then from Lemma~\ref{lem:approximation}, we obtain
\(
 \|h\|_{C^{1,1}(\overline{B^+_{6\sqrt n}})}\le c
\)
and for any $\zeta>0$
\begin{equation}\label{bdd:u-h}
 \|u-h\|_{L^\infty(B^+_{6\sqrt n})}
 +\|f-G(D^2h,Dh,h,\cdot)\|_{L^n(B^+_{6\sqrt n})}
       \le\zeta,
\end{equation}
for some sufficiently small  $\delta>0$.
Now we extend $h$ continuously outside $B^+_{6\sqrt n}$ so that
$\|u-h\|_{L^\infty(B^+_{8\sqrt n})}\le \zeta$ and
$h=u$ outside $B^+_{7\sqrt n}$.

As in the proof of Lemma~\ref{lem:approximation}, we see that
\[
 \mathcal P^-(D^2(u-h))-\delta|D(u-h)|\le g,
 \quad
 \mathcal P^+(D^2(u-h))+\delta|D(u-h)|\ge -g
 \quad\text{in }B^+_{6\sqrt n}
\]
in the $L^n$-viscosity sense, where $g:=|f-G(D^2h,Dh,h,\cdot)|+\delta|u-h|$ on $B^+_{6\sqrt n}$. Moreover, it follows from \eqref{bdd:u-h} that
 \(
 \|g\|_{L^n(B^+_{6\sqrt n})} \le c \zeta.
\)

Set $Q_d:=(Q_1^{n-1}\times(0,1))\cap\{x_n\ge d\}$ and $r=d/4$.
Choose finitely many $z_l\in Q_d$ such that
\(
 Q_d\subset\bigcup_{l=1}^{N}B_{r/2}(z_l)
\)
with  $B_r(z_l)\Subset B^+_{6\sqrt n}$ and $N\le c(n)r^{-n}.$
 Then applying Lemma~\ref{lem:interior-contact} with $u-h$, we obtain
\begin{equation}\label{bdd:A_1}
 |\mathcal A_1(u-h,B_r(z_l))\cap B_{r/2}(z_l)|
 \le c r^n \left(r^{-2}\|u-h\|_\infty
                         +r^{-1}\|g\|_{L^n(B_r(z_l))} \right)^\sigma \le c r^{n-2\sigma}\zeta^{\sigma}.
\end{equation}

Set $v:=u-h$ for simplicity.
Let
\(
 x\in\underline{\mathcal G}_1(v,B_r(z_l))
       \cap B_{r/2}(z_l) \cap Q_d.
\)
Then there exists $p\in\mathbb R^n$ such that
\[
 v(y)\ge v(x)+p\cdot(y-x)-\frac12|y-x|^2
 \quad\text{for }y\in B_r(z_l).
\]
Testing at $y=x\pm(r/4)e_i$, we obtain
\[
 |p|\le c \Big(r+\frac{\zeta}{r}\Big)\le c r,
 \quad\text{provided }\zeta\le r^2.
\]
For $y\in B^+_{8\sqrt n}\setminus B_r(z_l)$,
we have $|y-x|\ge |y-z_l|-|x-z_l|\ge r/2$, and hence
\[
 |v(y)-v(x)-p\cdot(y-x)|
 \le 2\zeta+c r|y-x|
 \le c_0|y-x|^2.
\]
Taking $M_1\ge\max\{1,2 c_0\}$, we therefore have
\[
 v(y)\ge v(x)+p\cdot(y-x)-\frac {M_1}2|y-x|^2
 \quad\text{for }y\in B^+_{8\sqrt n}.
\]

For $y\in B^+_{6\sqrt n}$, we derive that
\[
 \begin{aligned}
 &h(y)-h(x)-Dh(x)\cdot(y-x)
\\
 &\quad=\int_0^1
   [Dh(x+t(y-x))-Dh(x)]\cdot(y-x)\,dt\\
 &\quad\ge-c|y-x|^2
 \end{aligned}
\]
from \eqref{bdd:h1}.

For $y\in B^+_{8\sqrt n}\setminus B^+_{6\sqrt n}$,
since $x\in Q_d$, we have
\(
 |y-x|\ge |y|-|x| \ge 4\sqrt{n},\) and
 \(
 |h(y)|\le1+\zeta\le2.
\)
Then we infer
\[
 h(y)-h(x)-Dh(x)\cdot(y-x)
\ge-c(1+|y-x|) \ge -c\Big(\frac{1}{16n}+\frac{1}{4\sqrt{n}}\Big)|y-x|^2.
\]
Thus, choosing $M_2=M_2(n,c_\star)>0$ sufficiently large,
we obtain
\[
 h(y)\ge h(x)+Dh(x)\cdot(y-x)-M_2|y-x|^2
 \quad\text{for }y\in B^+_{8\sqrt n}.
\]
Adding these inequalities and choosing a fixed
$M_0\ge M_1+2M_2$ with $M_0>1$, we obtain
\[
 u(y)\ge u(x)+(p+Dh(x))\cdot(y-x)-\frac{M_0}2 |y-x|^2
 \quad\text{for }y\in B^+_{8\sqrt n}.
\]
Consequently, it follows that
\[
 \underline{\mathcal G}_1(v,B_r(z_l))
       \cap B_{r/2}(z_l) \cap Q_d
 \subset
 \underline{\mathcal G}_{M_0}(u,B^+_{8\sqrt n}).
\]

Applying the same argument to $-v$ and $-h$,
we conclude that
\[
 \mathcal G_1(v,B_r(z_l))\cap B_{r/2}(z_l) \cap Q_d
 \subset \mathcal G_{M_0}(u,B^+_{8\sqrt n}),
\]
which implies that
\[
 \mathcal A_{M_0}(u,B^+_{8\sqrt n})\cap B_{r/2}(z_l) \cap Q_d
 \subset
 \mathcal A_1(v,B_r(z_l))\cap B_{r/2}(z_l).
\]
Since $Q_d\subset\bigcup_{l=1}^N B_{r/2}(z_l)$, it follows from \eqref{bdd:A_1} that
\[
 \begin{aligned}
& |\mathcal A_{M_0}(u,B^+_{8\sqrt n})\cap \big(Q_1^{n-1}\times(0,1)\big)|\\
 &\quad \le |\big( Q_1^{n-1}\times(0,1)\big) \setminus Q_d|
   +\sum_{l=1}^N
      |\mathcal A_1(u-h,B_r(z_l))\cap B_{r/2}(z_l)|\\
 &\quad \le c d+c Nr^{n-2\sigma}\zeta^\sigma  \le c d+c r^{-2\sigma}\zeta^\sigma
 = c d+c  \Big(\frac{d}{4}\Big)^{-2\sigma}\zeta^\sigma.
 \end{aligned}
\]
Choose $d\in(0,1)$ first so that $cd\le\varepsilon/2$,
and fix a finite covering of $Q_d$ as above. Then choose $\zeta>0$ sufficiently small that
\[
 0<\zeta\le(d/4)^2\quad \text{ and } \quad
 c  \Big(\frac{d}{4}\Big)^{-2\sigma}\zeta^\sigma\le\frac{\varepsilon}{2}.
\]
Finally, choose $\delta>0$ sufficiently small for \eqref{bdd:u-h}. Therefore, we obtain the desired estimates \eqref{est:contact}, where the opening $M_0$ is independent of $\varepsilon$.

\end{proof}

\begin{rmk}\label{rmk:interior_one-step-contact}
The interior version of
Lemma~\ref{lem:one-step-contact} follows by the same
argument, replacing
$B^+_{8\sqrt n}\supset B^+_{7\sqrt n}\supset B^+_{6\sqrt n}$
with
$B_{4\sqrt n}\supset B_{3\sqrt n}\supset B_{2\sqrt n}$
and $Q_1^{n-1}\times(0,1)$ with $Q^n_1(0)$.
Indeed, the frozen comparison solution satisfies the
interior $C^{1,1}$ estimate on $B_{2\sqrt n}$, and hence
the contact-set argument applies directly to $Q^n_1(0)$
without removing the boundary strip $\{0<x_n<d\}$.
Taking $M_0$ sufficiently large and $\delta$ sufficiently
small, if necessary, we obtain the same estimate,
where $M_0$ is independent of $\varepsilon$.
\end{rmk}

\begin{rmk}\label{rmk:contact-variants}

The estimate \eqref{est:contact} in Lemma~\ref{lem:one-step-contact} also
holds for translated axis-parallel unit cubes contained
in $B^+_{5\sqrt n}$ and affine flat-boundary data whose
values and tangential gradient are bounded by $1$,
by the same argument as in the proof of  Lemma~\ref{lem:one-step-contact} and Remark~\ref{rmk:interior_approximation}.

The supporting inequalities may also be required to
hold on a larger bounded domain $U$ containing
$B^+_{8\sqrt n}$ in the boundary case, or $B_{4\sqrt n}$
in the interior case, provided that $u$ is continuous on $U$ and
\[
 |u(y)|\le1+|y|^2
 \quad\text{for }y\in U.
\]
In the boundary case, assume additionally that
$U\subset\{x_n>0\}$.
Indeed, extend $u-h$ from $B^+_{6\sqrt n}$
(resp.\ $B_{2\sqrt n}$) continuously to a function $v$ on $U$
such that $|v|\le\zeta$ and $v=0$ outside $B^+_{7\sqrt n}$
(resp.\ $B_{3\sqrt n}$).
Defining the extended $h$ by $h=u-v$, we obtain
\[
 |h(y)|\le1+|y|^2+\zeta
 \quad\text{for }y\in U.
\]
The target cube has a fixed positive distance from
the curved boundary of the region where $h$ is
$C^{1,1}$. Thus the same supporting-paraboloid
argument applies using this quadratic bound.
Enlarging $M_0=M_0(n,c_\star)$ and decreasing $\delta$
if necessary, we use the same constants in these forms,
with $M_0$ independent of $U$ and $\varepsilon$.

\end{rmk}

Next, we establish the weighted power decay estimate
\eqref{eq:18} by combining
Lemma~\ref{lem:one-step-contact} with
Lemma~\ref{lem:weighted-dyadic}.
The proof follows the normalization and dyadic argument
of \cite[Lemmas~7.11--7.12]{CCbook95};
see also \cite[Lemma~2.15]{Win09}.

\begin{lem} \label{lem81}
 Let $w\in A_q$ for some $q>1$ and let
$u\in C\bigl(B^+_{8\sqrt n}\cup(B_{8\sqrt n}\cap\{x_n=0\})\bigr)$
be an $L^n$-viscosity solution of
    $$\left\{\begin{aligned}
G(D^2u,Du,u,x)&=f \text{ in } B^+_{8\sqrt{n}}\\
    u&=0 \text{ on } B_{8\sqrt{n}}\cap\{x_n=0\}
    \end{aligned}\right.$$
    with $\|u\|_{L^{\infty}(B^+_{8\sqrt{n}})}\le 1$. Suppose that $F^{\star}$ exists and
$F^{\star}(D^2v,0,0,x_0)=0$ has the interior and flat-boundary estimates of Assumption A for any  $x_0 \in \overline{B^+_{8\sqrt n}}$, with the same constant
$c_\star$.
For any $\varepsilon\in(0,1)$, there exist $M=M(n,c_{\star})>1$ and  $\delta=\delta(n,\lambda,\Lambda,q,c_{\star},[w]_q,\varepsilon)\in(0,1)$\ such that if
$\|f\|_{L^n(B^+_{8\sqrt{n}})}\le\delta$,  $G$ satisfies \eqref{eq:2} with
$0\leq\kappa_G,\nu_G\leq\delta$
and
    \[
      |G(X,0,0,x)-F^\star(X,0,0,x)|\leq\delta(1+\|X\|),
    \]
for all $X\in S(n)$ and a.e. $x\in B^+_{8\sqrt n}$, and
    $$
    \left(\fint_{B_r(x_0)\cap B^+_{8\sqrt{n}}}\beta_{F^{\star}}(x,x_0)^ndx\right)^{1/n}\le \delta
    $$
for every $x_0\in\overline{B^+_{8\sqrt n}}$ and every $r>0$, then extending $f$ by zero outside $B^{+}_{8\sqrt{n}}$, for $j=0,1,2,\dots$, we have

    \begin{equation*}\begin{aligned}
    &w\left(\mathcal{A}_{M^{j+1}}(u,B^+_{8\sqrt{n}})\cap (Q^{n-1}_1\times(0,1))\right) \\&\le\varepsilon w \left(\big(\mathcal{A}_{M^j}(u,B^+_{8\sqrt{n}})\cap (Q^{n-1}_1\times(0,1))\big)\cup \{x\in Q^{n-1}_1\times(0,1): \mathcal{M}(f^n)(x)\ge(\eta M^j)^n\}\right)
    \end{aligned}\end{equation*}
    for some constant $\eta=\eta(n,\lambda,\Lambda,q,c_\star,[w]_q,\varepsilon)>0$.
 Furthermore, we have
      \begin{equation}\label{eq:18} \begin{aligned}
   & w\left(\mathcal{A}_{M^j}(u,B^+_{8\sqrt{n}})\cap (Q^{n-1}_1\times(0,1))\right) \\
   & \quad \le\varepsilon^jw(Q^{n-1}_1\times(0,1))
    +\sum^{j-1}_{i=0}\varepsilon^{j-i}w\left(\{x\in Q^{n-1}_1\times(0,1): \mathcal{M}(f^n)(x)\ge(\eta M^i)^n\}\right).
    \end{aligned}\end{equation}
\end{lem}

\begin{proof}
Fix $\varepsilon\in(0,1)$.
    Let $c_A\ge1$ and
$\theta>0$ be the constants in
Lemma~\ref{lem:weighted-dyadic}, and choose
\(
 \tau=\left(\frac{\varepsilon}{c_A}\right)^{1/\theta}
 \in(0,1).
\)
Choose $M_0=M_0(n,c_\star)>1$ sufficiently large so that
Lemma~\ref{lem:one-step-contact} and
Remark~\ref{rmk:contact-variants} hold with $\varepsilon$
replaced by $\tau$.
Note that $M_0$ is independent of $\tau$.
Choose a sufficiently large $C_0=C_0(n)>1$ as specified below
and set $M=C_0M_0$.
For $j=0,1,2,\ldots$, we define
\[
 \begin{aligned}
 D_j&=\mathcal A_{M^{j+1}}(u,B^+_{8\sqrt n})
                   \cap(Q_1^{n-1}\times(0,1)),\\
 E_j&=(\mathcal A_{M^j}(u,B^+_{8\sqrt n})
                   \cap(Q_1^{n-1}\times(0,1)))
 \cup\{x\in Q_1^{n-1}\times(0,1):
                     \mathcal M(f^n)(x)\geq(\eta M^j)^n\}.
 \end{aligned}
\]
Choose $\delta$ sufficiently small for
Lemma~\ref{lem:one-step-contact} with $\varepsilon$
replaced by $\tau$. Since $M^{j+1}\ge M_0$, the estimate
\eqref{est:contact} implies
\begin{equation}\label{est:initial}
 |D_j|\le |\mathcal A_{M_0}(u,B^+_{8\sqrt n})
       \cap(Q_1^{n-1}\times(0,1))|\le \tau =\tau|Q_1^{n-1}\times(0,1)|.
\end{equation}

Let $Q$ be a proper dyadic subcube of
$Q_1^{n-1}\times(0,1)$, and let $\widehat Q$ denote its
dyadic predecessor, so that
$Q\subset\widehat Q$ and $|\widehat Q|=2^n|Q|$.
We now prove the following implication
\begin{equation}\label{dya_impli}
 |D_j\cap Q|>\tau|Q|
 \quad\Longrightarrow\quad
 \widehat Q\subset E_j.
\end{equation}

Suppose that $\widehat Q\not\subset E_j$.
Choose $x_1\in\widehat Q\setminus E_j$.
Then we have that
  $x_1\in \mathcal G_{M^j}(u,B^+_{8\sqrt n})$ and  $\mathcal{M}(f^n)(x_1)< (\eta M^j)^n$.
 Since $x_1\in \mathcal G_{M^j}(u,B^+_{8\sqrt n})$,
  there exists an affine function $L_1$ such that
 \begin{equation}\label{ineq:contact-u}
 |u(x)-L_1(x)|\leq\frac{M^j}{2}|x-x_1|^2 \quad \text{ for } x \in B^+_{8\sqrt n}.
  \end{equation}
We also note that
\(
 |DL_1|+\|L_1\|_{L^\infty(B^+_{8\sqrt n})}\leq  cM^j.\)
Indeed,
since $L_1$ is affine, its derivatives satisfy
\[
 \partial_{x_i}L_1
 =L_1(e_n+e_i)-L_1(e_n),
 \qquad i=1,\ldots,n,
\]
where $e_i$ denotes the $i$th standard basis vector of
$\mathbb R^n$. By \eqref{ineq:contact-u},
$\|u\|_\infty\le1$, and $M^j\ge1$, we have
\[
| \partial_{x_i}L_1|\le |L_1(e_n)|+|L_1(e_n+e_i)|
 \le c(n)M^j,\qquad i=1,\ldots,n,
\]
and so $|DL_1|\le c(n)M^j$. Moreover, since
\(
 L_1(x)=L_1(e_n)+DL_1\cdot(x-e_n),
\)
we obtain
\[
|DL_1|+ \|L_1\|_{L^\infty(B^+_{8\sqrt n})}
 \le |DL_1|+|L_1(e_n)|+(8\sqrt n+1)|DL_1|
 \le c(n)M^j.
\]

Now we write $Q=Q^n_r(c)$ with $c=(c',c_n)$.
If $c_n<4\sqrt n\,r$, take $\xi=(c',0)$ and consider
$x=\xi+ry \in B^+_{8r\sqrt n}(\xi)$; otherwise take $\xi=c$ and consider
 $x=\xi+ry \in B_{4r\sqrt n}(\xi)$.  In either case, the chosen comparison domain, $B^+_{8r\sqrt n}(\xi)$ or $B_{4r\sqrt n}(\xi)$, is contained in  $B^+_{8\sqrt n}$.
For a large $C_0=C_0(n)>1$, we define
\[
 \tilde u(y)=\frac{u(\xi+ry)-L_1(\xi+ry)}{C_0M^jr^2},
 \qquad \tilde f(y)=\frac{f(\xi+ry)}{C_0M^j},
\]
so that $\widetilde G(D^2\tilde u,D\tilde u,
\tilde u,y)=\tilde f$, where
\[
 \widetilde G(X,z,s,y)=\frac1{C_0M^j}
 G\bigl(C_0M^jX,C_0M^jrz+DL_1,C_0M^jr^2s+L_1(\xi+ry),\xi+ry\bigr).
\]
Here, from \eqref{ineq:contact-u}, we see that
\(
 |\tilde u(y)|
 \le \frac{|\xi+ry-x_1|^2}{2C_0r^2}.
\)
Since $x_1\in\widehat Q$, we have
$|x_1-c|\le \frac32\sqrt n\,r$.
When $c_n<4\sqrt n\,r$, we consider  $x=\xi+ry \in B^+_{8r\sqrt n}(\xi)$, and so
\begin{equation}\label{ineq1:x_1}
 |\xi+ry-x_1|= |x-x_1| \le |x-\xi|+|\xi-c|+|c-x_1|
 \le r|y|+c_n+|c-x_1|
 \le c(n)r
 \quad\text{for }y\in B^+_{8\sqrt n}.
\end{equation}
Similarly, when  $c_n \ge 4\sqrt n\,r$, we consider  $x=\xi+ry \in B_{4r\sqrt n}(\xi)$, and so
\begin{equation}\label{ineq2:x_1}
 |\xi+ry-x_1|
 \le r|y|+|c-x_1|
 \le c(n)r
 \qquad\text{for }y\in B_{4\sqrt n}.
\end{equation}
Thus, choosing $C_0=C_0(n)>1$ sufficiently large, we obtain
\( \|\tilde u\|_{L^\infty(B^+_{8\sqrt n})}\le1
\) if $c_n<4\sqrt n\,r$, and \( \|\tilde u\|_{L^\infty(B_{4\sqrt n})}\le1
\) if $c_n\ge4\sqrt n\,r$.

 In either case, the chosen half-ball $B^+_{8r\sqrt n}(\xi)$ or ball $B_{4r\sqrt n}(\xi)$  is contained
in $B_{C_nr}(x_1)$ for some $C_n=C_n(n)$.
Since $\mathcal{M}(f^n)(x_1)< (\eta M^j)^n$, we derive
\[
 \int_{B_{C_nr}(x_1)}|f(x)|^n\,dx
 \le |B_{C_nr}|\,\mathcal{M}(|f|^n)(x_1)
 \le c(n)r^n(\eta M^j)^n,
\]
where $f$ is extended by zero outside $B^+_{8\sqrt n}$.
Thus, we obtain
\(  \|\tilde f\|_{L^n(B^+_{8\sqrt n})}\le c(n)\eta
\) if $c_n<4\sqrt n\,r$, and \( \|\tilde f\|_{L^n(B_{4\sqrt n})}\le c(n)\eta
\) if $c_n\ge4\sqrt n\,r$.

Set
\(
 \widetilde F^\star(X,0,0,y)
 :=F^\star(X,0,0,\xi+ry).
\) Using the positive homogeneity of $F^\star$, the structural
condition for $G$, and the recession approximation assumption,
we obtain
\[
\begin{aligned}
 &|\widetilde G(X,0,0,y)-\widetilde F^\star(X,0,0,y)|\\
 &\quad=\frac{1}{C_0M^j}
 \bigl|G(C_0M^jX,DL_1,L_1(\xi+ry),\xi+ry)
       -F^\star(C_0M^jX,0,0,\xi+ry)\bigr|\\
 &\quad\le\frac{1}{C_0M^j}
 \bigl|G(C_0M^jX,DL_1,L_1(\xi+ry),\xi+ry)
       -G(C_0M^jX,0,0,\xi+ry)\bigr|\\
 &\qquad+\frac{1}{C_0M^j}
 \bigl|G(C_0M^jX,0,0,\xi+ry)
       -F^\star(C_0M^jX,0,0,\xi+ry)\bigr|\\
 &\quad\le
 \frac{\kappa_G|DL_1|+\nu_G|L_1(\xi+ry)|}{C_0M^j}
 +\frac{\delta}{C_0M^j}+\delta\|X\|\\
 &\quad\le\delta\|X\|
 +\frac{\delta}{C_0M^j}
 \bigl(1+|DL_1|+|L_1(\xi+ry)|\bigr)
 \le c(n)\delta(1+\|X\|),
\end{aligned}
\]
where the last two inequalities follow from
$\kappa_G,\nu_G\le\delta$, $M^j\ge1$, and
$|DL_1|+\|L_1\|_{L^\infty(B^+_{8\sqrt n})}\le c(n)M^j$.
Moreover, from \eqref{eq:2}, we have
\(  \kappa_{\widetilde G}\leq r\delta \) and \(
 \nu_{\widetilde G}\leq r^2\delta.
\)
The mean-oscillation bounds are preserved by this change
of variables. Indeed, set $D_r=(B^+_{8\sqrt n}-\xi)/r = \big\{ y \in \mathbb{R}^n : \xi+ry \in B^+_{8\sqrt n} \big\}$ and $x_0=\xi+ry_0$.
Then the change of variables $x=\xi+ry$ yields
\[
 \fint_{B_\rho(y_0)\cap D_r}
 \beta_{\widetilde F^\star}(y,y_0)^n\,dy
 =
 \fint_{B_{r\rho}(x_0)\cap B^+_{8\sqrt n}}
 \beta_{F^\star}(x,x_0)^n\,dx
 \le\delta^n.
\]
In particular, taking $y_0=0$, we obtain
\(
 \|\beta_{\widetilde F^\star}(\cdot,0)\|_{L^n(B^+_{7\sqrt n})}
 \le |B^+_{7\sqrt n}|^{1/n}\delta
 \le c(n)\delta
\)
if $c_n<4\sqrt n\,r,$ and
\(
 \|\beta_{\widetilde F^\star}(\cdot,0)\|_{L^n(B_{3\sqrt n})}
 \le |B_{3\sqrt n}|^{1/n}\delta
 \le c(n)\delta \)
 if $c_n\ge4\sqrt n\,r.$

From \eqref{ineq:contact-u}, we have that
\begin{equation}\label{ineq:tcontact}
 |\tilde u(y)|
 \le \frac{|\xi+ry-x_1|^2}{2C_0r^2} =\frac{1}{2C_0} \bigg|y - \frac{x_1-\xi}{r} \bigg|^2 \le \frac{c(n)}{C_0}(|y|^2 +1)  \quad \text{ for } y \in D_r,
\end{equation}
since $|x_1 - \xi | \le c(n)r$
in the same way as in the proof of \eqref{ineq1:x_1} and \eqref{ineq2:x_1}.
In the boundary case, $u=0$ implies that
\[
 \tilde u(y',0)
 =-\frac{L_1(\xi+r(y',0))}{C_0M^jr^2},
 \qquad |y'|<8\sqrt n,
\]
which is affine in $y'$. By continuity of $u$, the preceding bound \eqref{ineq:tcontact} also holds on the flat boundary, and so
\(
 |\tilde u(y',0)| \le c(n)C_0^{-1}(|y'|^2+1)\le c(n)C_0^{-1}.
\)
Since $\tilde u(y',0)$ is affine in $y'$, its tangential derivatives satisfy
\[
 \partial_{y_i}\tilde u(y',0)
 =\tilde u(e_i',0)-\tilde u(0,0),
 \qquad i=1,\ldots,n-1,
\]
where $e_i'$ is the $i$th standard basis vector of
$\mathbb R^{n-1}$.
Consequently,
\[
 \sup_{|y'|<8\sqrt n}|\tilde u(y',0)|
 +|D_{y'}\tilde u(y',0)|
 \le c(n) C_0^{-1},
\]
which implies that the affine flat-boundary values and their tangential gradient are uniformly bounded independently of $r$ and $j$.

Increasing $C_0$ if necessary, the previous bounds give
$|\tilde u(y)|\le1+|y|^2$ on $D_r$ and, in the boundary case,
\[
 \sup_{|y'|<8\sqrt n}|\tilde u(y',0)|
 +|D_{y'}\tilde u(y',0)|\le1.
\]
The unit cube $(Q-\xi)/r$ is contained in $B^+_{5\sqrt n}$
in the boundary case, since its center is $(0,c_n/r)$ with
$c_n/r<4\sqrt n$; in the interior case it is $Q^n_1(0)$.

In the boundary case, we apply
Lemma~\ref{lem:one-step-contact} to the translated unit cube
with affine flat-boundary data, as described in
Remark~\ref{rmk:contact-variants}; in the interior case,
we use Remark~\ref{rmk:interior_one-step-contact}.
In both cases, Remark~\ref{rmk:contact-variants} allows the
supporting inequalities to hold on $D_r$.
Therefore,
taking $\delta,\eta$ sufficiently small, we apply
Lemma~\ref{lem:one-step-contact} in the forms described
above, with $\varepsilon$ replaced by $\tau$, to obtain
\[
 \bigl|\mathcal A_{M_0}(\tilde u,D_r)
       \cap((Q-\xi)/r)\bigr|
 \le\tau\bigl|(Q-\xi)/r\bigr|=\tau.
\]
Recalling $M=C_0M_0$ and scaling back, we obtain
\[
 \begin{aligned}
 |D_j\cap Q|
 &=r^n\bigl|\mathcal A_{M_0}
       (\tilde u,(B^+_{8\sqrt n}-\xi)/r)
                         \cap((Q-\xi)/r)\bigr| \le \tau|Q|,
 \end{aligned}
\]
which proves \eqref{dya_impli}.

We note that $D_j\subset E_j$ by monotonicity of the contact sets.
The density estimate \eqref{est:initial} and \eqref{dya_impli}
verify the hypotheses of Lemma~\ref{lem:weighted-dyadic}.
Therefore, Lemma~\ref{lem:weighted-dyadic} yields
\(
 w(D_j)\le c_A\tau^\theta w(E_j)=\varepsilon w(E_j),
\)
which implies the first desired estimate. In particular, we have
\[
 \begin{aligned}
 &w\bigl(\mathcal A_{M^{j+1}}(u,B^+_{8\sqrt n})\cap (Q^{n-1}_1\times (0,1))\bigr)\\
 &\le
 \varepsilon
 w\bigl(\mathcal A_{M^j}(u,B^+_{8\sqrt n})\cap (Q^{n-1}_1\times (0,1))\bigr)\\
 &\quad+\varepsilon
 w\bigl(\{x\in Q^{n-1}_1\times (0,1):
 \mathcal M(|f|^n)(x)\ge(\eta M^j)^n\}\bigr)
 \end{aligned}
\]
for $j=0,1,\dots$.
Hence, by iterating these estimates, we conclude the desired estimates (\ref{eq:18}).

\end{proof}

\begin{rmk}\label{rmk:interior-power-decay}
The interior version of Lemma~\ref{lem81} holds with
$B^+_{8\sqrt n}$ and $Q_1^{n-1}\times(0,1)$ replaced by
$B_{4\sqrt n}$ and $Q^n_1(0)$, respectively,
under the corresponding assumptions and without
the flat-boundary condition.
In this case, only the interior $C^{1,1}$ estimates
for the frozen equations are required.
The proof follows the same normalization and dyadic
argument, using Remark~\ref{rmk:interior_one-step-contact}.
The opening $M=M(n,c_\star)>1$ can also be chosen
independently of $\varepsilon$ in the interior case.

\end{rmk}

Now, we prove Theorem \ref{thm2}, the main result of this section.
\begin{proof}[Proof of Theorem \ref{thm2}]
 Given the $N$-function $\Phi$, we denote $\Psi(t)=\Phi(t^n)$ for $t\in[0,\infty)$. Then it can be easily seen that $\Psi$ becomes an $N$-function satisfying $\Delta_2\cap\nabla_2$-condition and that $i(\Psi)=ni(\Phi)$. We further note that $w\in A_{i(\Phi)}\subset A_{i(\Psi)}$ by virtue of the monotonicity property for the Muckenhoupt classes.

 By Lemma~\ref{emb}, there exists $c_e\ge1$ such that
\begin{equation}\label{est:emb}
 \|g\|_{L^n(B^+_1)}
 \le c_e\|g\|_{L_w^\Psi(B^+_1)}
 \qquad\text{for }g\in L_w^\Psi(B^+_1).
\end{equation}
Choose $\delta>0$ sufficiently small so that it does not
exceed the smallness constant in Lemma~\ref{lem81}
and satisfies $c_e\delta\le1$.
Here $\varepsilon$ will be chosen later.
The choice of $\delta$ is independent of $\rho$ and $x_0$.

We choose the constant $\varepsilon_*$ in the theorem
so that $0<\varepsilon_*\le\delta/2$. By hypothesis,
\begin{equation}\label{condi:relative-local}
 |F(X,0,0,x)-F^\star(X,0,0,x)|
 \le \varepsilon_*\|X\|.
\end{equation}

  Fix a point $x_0\in B_{1/2}\cap\{x_n=0\}$ and choose $\rho\in (0, \frac{1}{16\sqrt{n}})$ sufficiently small that $16\rho\sqrt n\,\le r_0$, $\rho\kappa\le\delta$,
and $\rho^2\nu\le\delta$.
Under these choices, it follows that $B^+_{8\rho\sqrt{n}}(x_0)\subset B^+_1$. We define $\tilde{w}(x):=w(\rho x+x_0)$ and then it is clear that $\tilde{w}\in A_{i(\Phi)}$.
Set $\mu:=\delta/2$ and
\[
 L:=\rho^{-1}\delta^{-1}
 \|f\|_{L_w^\Psi(B^+_{8\rho\sqrt n}(x_0))}
 +\rho^{-2}
 \|u\|_{L^\infty(B^+_{8\rho\sqrt n}(x_0))}.
\]
If $L=0$, then $u\equiv0$ in
$B^+_{8\rho\sqrt n}(x_0)$, and the local estimate
is immediate.
Suppose that $L >0$.

We define
$\tilde u(x)=\frac{\mu}{L\rho^2}u(\rho x+x_0)$.
One can check that $\tilde u$ is an $L^n$-viscosity
solution of
\[
 \left\{\begin{aligned}
 \tilde F(D^2\tilde u,D\tilde u,\tilde u,x)
 &=\tilde f &&\text{in }B^+_{8\sqrt n},\\
 \tilde u&=0 &&\text{on }B_{8\sqrt n}\cap\{x_n=0\},
 \end{aligned}\right.
 \]
    where
    \[
     \tilde F(X,z,s,x)=\frac\mu L
       F\left(\frac L\mu X,\frac{L\rho}\mu z,
                          \frac{L\rho^2}\mu s,\rho x+x_0\right) \quad  \text{ and }  \quad \tilde f(x)=\frac\mu L f(\rho x+x_0).
    \]
The ellipticity constants of $\tilde F$ coincide with those of $F$,
and its lower-order constants are $\rho\kappa$
and $\rho^2\nu$.
From the definition of $L$, we note that $  L\ge\rho^{-2}\|u\|_{L^\infty(B^+_{8\rho\sqrt n}(x_0))}$ and $ L\ge\rho^{-1}\delta^{-1}
       \|f\|_{L_w^\Psi(B^+_{8\rho\sqrt n}(x_0))}.$
Then  by \eqref{condi:relative-local} and homogeneity of $F^\star$, we have that
    \[
      |\tilde F(X,0,0,x)-\tilde F^\star(X,x)|
       \le\varepsilon_*\|X\|
       \le\delta(1+\|X\|),
    \]
    where    $  \tilde F^\star(X,x)=F^\star(X,0,0,\rho x+x_0).$
        Applying  \eqref{est:emb} to
$f\chi_{B^+_{8\rho\sqrt n}(x_0)}$ on $B^+_1$, we obtain
\[
 \|\tilde f\|_{L^n(B^+_{8\sqrt n})}
 =\frac{\mu}{L\rho}
       \|f\|_{L^n(B^+_{8\rho\sqrt n}(x_0))}
       \le\frac{c_e\mu}{L\rho}
       \|f\|_{L_w^\Psi(B^+_{8\rho\sqrt n}(x_0))}
 \le\frac{c_e}2\delta^2\le\delta.
\]
Moreover, we have
\[
 \|\tilde u\|_{L^\infty(B^+_{8\sqrt n})}
 \le\mu\le1,
 \qquad
 \frac{\mu}{L}\|f\|_{L_w^\Psi(B^+_{8\rho\sqrt n}(x_0))}
 \le\frac{\rho\delta^2}{2}\le1.
\]

For $x_1\in\overline{B^+_{8\sqrt n}}$ and
$0<r\le16\sqrt n$, we have $\rho r\le r_0$ and
\[
 \begin{aligned}
 &\left(
 \fint_{B_r(x_1)\cap B^+_{8\sqrt n}}
 \beta_{\tilde F^\star}(x,x_1)^n\,dx
 \right)^{1/n}
 =
 \left(
 \fint_{B_{\rho r}(\rho x_1+x_0)
          \cap B^+_{8\rho\sqrt n}(x_0)}
 \beta_{F^\star}(z,\rho x_1+x_0)^n\,dz
 \right)^{1/n}\\
 &\quad\le c(n)^{1/n}
 \left(
 \fint_{B_{\rho r}(\rho x_1+x_0)\cap B^+_1}
 \beta_{F^\star}(z,\rho x_1+x_0)^n\,dz
 \right)^{1/n}
 \le\delta,
 \end{aligned}
\]
where we used
\[
 \frac{|B_{\rho r}(\rho x_1+x_0)\cap B^+_1|}
      {|B_{\rho r}(\rho x_1+x_0)
          \cap B^+_{8\rho\sqrt n}(x_0)|}
 \le c(n)
\]
and chose the smallness constant in \eqref{eq:13}
to be at most $\delta/c(n)^{1/n}$.
For $r\ge16\sqrt n$, we have
\(
 B_r(x_1)\cap B^+_{8\sqrt n}
 =B^+_{8\sqrt n}
 =B_{16\sqrt n}(x_1)\cap B^+_{8\sqrt n}.
\)
Therefore,
\[
 \left(
 \fint_{B_r(x_1)\cap B^+_{8\sqrt n}}
 \beta_{\tilde F^\star}(x,x_1)^n\,dx
 \right)^{1/n}\le\delta
 \qquad
 \text{for all }x_1\in\overline{B^+_{8\sqrt n}}
 \text{ and }r>0.
\]
Moreover, since
\(
 \tilde F^\star(X,x_2)
 =F^\star(X,0,0,\rho x_2+x_0) \)
 and $
 \rho x_2+x_0\in\overline{B^+_1}$
 for $x_2\in\overline{B^+_{8\sqrt n}},$
the assumptions on $F^\star$ imply that the frozen equation
$\tilde F^\star(D^2v,x_2)=0$ has the interior and
flat-boundary $C^{1,1}$ estimates with the same constant
$c_\star$.

Together with the previous bounds, this verifies the
hypotheses of Lemma~\ref{lem81} with $G=\tilde F$
and comparison operator $\tilde F^\star$.
    Therefore, Lemma \ref{lem81} allows us to discover that
    \begin{equation}\label{eq:20}
 \begin{aligned}
   & \tilde{w}\left(\mathcal{A}_{M^j}(\tilde{u},B^+_{8\sqrt{n}})\cap(Q^{n-1}_1 \times (0,1))\right)\\
    &\quad \le \varepsilon^j\tilde{w}(Q^{n-1}_1 \times(0,1))
    +\sum^{j-1}_{i=0}\varepsilon^{j-i}\tilde{w}(\{x\in Q^{n-1}_1\times (0,1):\mathcal{M}(\tilde{f}^n)(x)\ge (\eta M^i)^n\})
    \end{aligned}
\end{equation}
    for some constants $M=M(n,c_{\star})>1$ and
$\eta=\eta(n,\lambda,\Lambda,c_{\star},\Phi,[w]_{i(\Phi)},\varepsilon)>0$.

    Since $\Phi\in \Delta_2$, there exists a positive constant $\xi=\xi(\Phi,M)$ such that $\Phi(M^n t)\le\ell^{\log_{2}M^n+1}_1\Phi(t):= \xi \Phi(t)$ for all $t>0$ by virtue of (\ref{eq:32}). Iterating this inequality, we obtain that $\Phi(M^{jn})\le\xi\Phi(M^{(j-1)n})\le \cdots\le\xi^j\Phi(1)$ for each $j\ge 1$. We also see that $\Phi(M^{jn})\le \xi^{j-i}\Phi(M^{in})$ for any $0\le i\le j-1$. Therefore, from the above estimates (\ref{eq:20}), we infer that
    \begin{equation}\label{eq:21}
 \begin{aligned}
    &\sum_{j\ge1}\Phi(M^{jn})\tilde{w}\left(\mathcal{A}_{M^j}(\tilde{u},B^+_{8\sqrt{n}})\cap(Q^{n-1}_1 \times (0,1))\right)  \\
    &\le \sum_{j\ge1}\Phi(M^{jn})\varepsilon^j\tilde{w}(Q^{n-1}_1 \times(0,1))\\
    & \qquad
    +\sum_{j\ge1}\Phi(M^{jn})\sum^{j-1}_{i=0}\varepsilon^{j-i}\tilde{w}(\{x\in Q^{n-1}_1\times (0,1):\mathcal{M}(\tilde{f}^n)(x)\ge (\eta M^i)^n\}) \\
    &\le \sum_{j\ge1}\xi^j\Phi(1)\varepsilon^j\tilde{w}(Q^{n-1}_1 \times(0,1))\\
    & \qquad
    +\sum_{j\ge1}\sum^{j-1}_{i=0}\xi^{j-i}\Phi(M^{in})\varepsilon^{j-i}\tilde{w}(\{x\in Q^{n-1}_1\times (0,1):\mathcal{M}(\tilde{f}^n)(x)\ge (\eta M^i)^n\}) \\
    &=\Phi(1)\tilde{w}(Q^{n-1}_1 \times(0,1))\sum_{j\ge1}(\xi\varepsilon)^j \\
    &\quad+\left(\sum_{\ell\ge1}(\xi\varepsilon)^{\ell}\right)\left(\sum_{i\ge0}\Phi(M^{in})\tilde{w}(\{x\in Q^{n-1}_1\times (0,1):\mathcal{M}(\tilde{f}^n)(x)\ge (\eta M^i)^n\})\right).
    \end{aligned}
\end{equation}
    On the other hand, we see that
$|\tilde{f}|^n\in L^{\Phi}_{\tilde w}(B^+_{8\sqrt{n}})$ because $|f|^n\in L^{\Phi}_w(B^+_1)$. Then Lemma \ref{lem11} implies
$\mathcal{M}(\tilde{f}^n)\in L^{\Phi}_{\tilde w}(B^+_{8\sqrt{n}})$ and
\begin{equation}\label{eq:22}\begin{aligned}
    \int_{B^+_{8\sqrt{n}}}\Phi(\mathcal{M}(\tilde{f}^n)(x))\tilde{w}(x)dx&\le c\int_{B^+_{8\sqrt{n}}}\Phi(|\tilde{f}(x)|^n)\tilde{w}(x)dx\\
    &=c\int_{B^+_{8\sqrt{n}}}\Phi\left(\left|\frac{\mu}{L}f(\rho x+x_0)\right|^n\right)w(\rho x+x_0)dx\\
    &=\frac{c}{\rho^n}\int_{B^+_{8\rho\sqrt{n}}(x_0)}\Phi\left(\left|\frac{\mu f(y)}{L}\right|^n\right)w(y)dy
    \le \frac{c}{\rho^n}\le c.
    \end{aligned}\end{equation}
  Here, the second inequality follows from
$\frac{\mu}{L}\|f\|_{L_w^\Psi(B^+_{8\rho\sqrt n}(x_0))}\le1$
and the unit ball property of the Luxemburg norm,
while the last inequality holds since $\rho$ is fixed.
Hence, applying Lemma~\ref{lem12} with $M^n$ and
$\eta^n/2$ in place of $M$ and $\eta$, respectively,
together with \eqref{eq:22}, we obtain
\begin{equation}\label{eq:23}
\begin{aligned}
    &\sum_{i\ge0}\Phi(M^{in})\tilde{w}(\{x\in Q^{n-1}_1\times(0,1): \mathcal{M}(\tilde{f}^n)(x)\ge (\eta M^i)^n\}) \\
    &\le \Phi(1)\tilde{w}(\{x\in Q^{n-1}_1\times(0,1):\mathcal{M}(\tilde{f}^n)(x)\ge \eta^n\})+c\int_{Q^{n-1}_1\times(0,1)}\Phi(\mathcal{M}(\tilde{f}^n)(x))\tilde{w}(x)dx\\
    &\le \Phi(1)\tilde{w}(Q^{n-1}_1\times (0,1))+c\int_{B^+_{8\sqrt{n}}}\Phi(\mathcal{M}(\tilde{f}^n)(x))\tilde{w}(x)dx\\
    &\le \Phi(1)\tilde{w}(Q^{n-1}_1\times (0,1))+c.
    \end{aligned}
\end{equation}
    Then combining (\ref{eq:23}) with (\ref{eq:21}), we have
    \begin{equation}\label{eq:24}
 \begin{aligned}
   & \sum_{j\ge1}\Psi(M^{j})\tilde{w}\left(\mathcal{A}_{M^j}(\tilde{u},B^+_{8\sqrt{n}})\cap(Q^{n-1}_1 \times (0,1))\right) \\
   & \quad =\sum_{j\ge1}\Phi(M^{jn})\tilde{w}\left(\mathcal{A}_{M^j}(\tilde{u},B^+_{8\sqrt{n}})\cap(Q^{n-1}_1 \times (0,1))\right)\\
    &\quad\le \Phi(1)\tilde{w}(Q^{n-1}_1\times (0,1))\sum_{j\ge1}(\xi\varepsilon)^j+\left(\Phi(1)\tilde{w}(Q^{n-1}_1 \times (0,1))+c \right)\sum_{\ell\ge1}(\xi\varepsilon)^\ell\\
    &\quad=\left(2\Phi(1)\tilde{w}(Q^{n-1}_1 \times (0,1))+c \right)\sum_{j\ge1}(\xi\varepsilon)^j\le c
    \end{aligned}
\end{equation}
    by taking $\varepsilon$ so that $\xi\varepsilon\le \frac{1}{2}$.
We remark that $\varepsilon$ is now fixed by this condition.

    From the definition of $\Theta$, it is clear that for each $j\ge 1$,
    $$
    \tilde{w}\left(\left\{x\in B^+_{1/2}:\Theta (\tilde{u}, B^{+}_{1/2})(x)>M^j \right\}\right)\le \tilde{w}\left(\mathcal{A}_{M^j}(\tilde{u}, B^+_{1/2})\right).
    $$
    Together with (\ref{eq:24}), we have
    $$\begin{aligned}
    \mathcal{S}_{\Theta}&:=\sum_{j\ge1}\Psi(M^j)\tilde{w}\left(\left\{x\in B^+_{1/2}: \Theta(\tilde{u},B^+_{1/2})(x)>M^j\right\}\right)\\
    & \le \sum_{j\ge1} \Psi(M^j)\tilde{w}\left(\mathcal{A}_{M^j}(\tilde{u},B^+_{1/2})\right)\\
    &\le\sum_{j\ge1}\Psi(M^{j})\tilde{w}\left(\mathcal{A}_{M^j}(\tilde{u},B^+_{8\sqrt{n}})\cap(Q^{n-1}_1 \times (0,1))\right)\le c
    \end{aligned}$$
    for some constant
$c=c(n,\lambda,\Lambda,c_{\star},\Psi, w,\rho)>0$. Therefore, applying Lemma \ref{lem12} again, it follows that $\Theta\big(\tilde{u},B^+_{1/2}\big)\in L^{\Psi}_{\tilde{w}}\big(B^+_{1/2}\big)$ with
    $$
    \int_{B^+_{1/2}}\Psi\left(\Theta(\tilde{u},B^+_{1/2})(x)\right)\tilde{w}(x)dx\le c\left( \tilde{w}\big(B^+_{1/2}\big)+\mathcal{S}_{\Theta}\right)\le c,
    $$
    whence, from (\ref{eq:6}), we obtain that
    $$
    \left\| \Theta (\tilde{u},B^+_{1/2})\right\|_{L^{\Psi}_{\tilde{w}}\big(B^+_{1/2}\big)}\le \int_{B^+_{1/2}}\Psi\left(\Theta(\tilde{u},B^+_{1/2})(x)\right)\tilde{w}(x)dx+1\le c
    $$
    for some constant
$c=c(n,\lambda,\Lambda,c_{\star},\Psi,w,\rho)>0$. Therefore, thanks to Lemma \ref{lem13}, we get $\|D^2\tilde{u}\|_{L^{\Psi}_{\tilde{w}}\big(B^+_{1/2}\big)}\le 8\|\Theta(\tilde{u},B^+_{1/2})\|_{L^{\Psi}_{\tilde{w}}\big(B^+_{1/2}\big)}\le c.$

Since $\rho\le1$, we note that
\[
 \begin{aligned}
 \int_{B^+_{\rho/2}(x_0)}
 \Psi\left(\frac{|D^2u(x)|}{(L/\mu)a}\right)w(x)\,dx
 &=\rho^n\int_{B^+_{1/2}}
 \Psi\left(\frac{|D^2\tilde u(y)|}{a}\right)
 \tilde w(y)\,dy\\
 &\le\int_{B^+_{1/2}}
 \Psi\left(\frac{|D^2\tilde u(y)|}{a}\right)
 \tilde w(y)\,dy
 \end{aligned}
\]
 for every $a>0$.
Hence, we obtain
 \begin{equation}\label{eq:25}
      \begin{aligned}
\|D^2u\|_{L_w^\Psi(B^+_{\rho/2}(x_0))}
&\le \frac{L}\mu
 \|D^2\tilde u\|_{L_{\tilde w}^\Psi\big(B^+_{1/2}\big)}  \\
 &\le \frac{c}{\delta}\left(
 \rho^{-1}\delta^{-1}
 \|f\|_{L_w^\Psi(B^+_{8\rho\sqrt n}(x_0))}
 +\rho^{-2}\|u\|_{L^\infty(B^+_{8\rho\sqrt n}(x_0))}
 \right)
   \end{aligned}
     \end{equation}
by applying the unit ball property and homogeneity of the Luxemburg norm with the definition of $L$.

Similarly, applying Remark~\ref{rmk:interior-power-decay}
and using the same rescaling and volume comparison
arguments on interior balls, we obtain the interior
analogue of \eqref{eq:25}.
Combining the interior and boundary estimates,
we obtain
\[
    \|D^2u\|_{L_w^{\Psi}(B^+_{1/2})}
    \leq c\left(
    \|f\|_{L_w^{\Psi}(B^+_1)}
    +\|u\|_{L^{\infty}(B^+_1)}\right)
\]
by a standard covering argument.

We finally prove the gradient estimate. Applying the same standard covering argument to $B^+_{3/4}$, 
we derive
\[
      \|D^2u\|_{L_w^\Psi(B^+_{3/4})}
      \le c \left(\|f\|_{L_w^\Psi(B^+_1)}
              +\|u\|_{L^\infty(B^+_1)}\right).
              \]
    Then we obtain
\[
    \begin{split}
      \|Du\|_{L_w^\Psi(B^+_{1/2})}
      &\le \|D^2u\|_{L_w^\Psi(B^+_{3/4})}
                 +c \|u\|_{L^\infty(B^+_{3/4})}\\
      &\le c\left(\|f\|_{L_w^\Psi(B^+_1)}
              +\|u\|_{L^\infty(B^+_1)}\right),
    \end{split}
    \]
    by applying the local estimates of \eqref{est:gradient} in Lemma~\ref{lem:interpolation} with
$V=B^+_{3/4}$, $V'=B^+_{1/2}$ and $\tau=1$.
Moreover, we note that
\(
 \|u\|_{L_w^\Psi(B^+_{1/2})}
 \le \|1\|_{L_w^\Psi(B^+_{1/2})}
      \|u\|_{L^\infty(B^+_{1/2})}.
\)

Combining the previous estimates, we conclude that
$u\in W_w^{2,\Psi}(B^+_{1/2})$ and obtain
\eqref{est:W2psi_boundary}.

\end{proof}

\begin{rmk}\label{rmk:local-uniform-recession}
The same proof applies to Theorems~\ref{thm111}
and \ref{thm2} under \eqref{cond:relative} in place of the recession
approximation condition, with the respective estimates
\[
 \|u\|_{W_w^{2,\Psi}(B_{1/2})}
 \le c\bigl(\|f\|_{L_w^\Psi(B_1)}
       +\|u\|_{L^\infty(B_1)}+K\bigr)
\]
and
\[
 \|u\|_{W_w^{2,\Psi}(B^+_{1/2})}
 \le c\bigl(\|f\|_{L_w^\Psi(B^+_1)}
       +\|u\|_{L^\infty(B^+_1)}+K\bigr).
\]
Here $\varepsilon_*$ is the small constant in the corresponding
local theorem, and the same $K\ge0$ as in \eqref{cond:relative}
appears in the estimate. The constant $c$ is independent of $K$.

To make the small constants uniform under changes of
coordinates, choose $0<\delta<1$ as in Lemma~\ref{lem81}
and Remark~\ref{rmk:interior-power-decay} with $q=i(\Phi)$.
As above, reduce the oscillation bounds in the two theorems
to account for the ratios of the volumes of the balls and
their intersections with the comparison domains.
Let $c_e\ge1$ be the embedding constant in \eqref{est:emb}
or its interior analogue. Set $\mu=\delta/(2c_e)$ instead of
requiring $c_e\delta\le1$. 
Thus, the constants $\varepsilon_*$ and $\delta$ can be chosen
to depend on $w$ only through $[w]_{i(\Phi)}$.
Indeed, in the preceding proof, choose
$0<\varepsilon_*\le\delta/2$ and replace $L$ by
\[
 L=\rho^{-1}\delta^{-1}
 \|f\|_{L_w^\Psi(B^+_{8\rho\sqrt n}(x_0))}
 +\rho^{-2}\|u\|_{L^\infty(B^+_{8\rho\sqrt n}(x_0))}+K.
\]
The case $L=0$ is immediate. For $L>0$, since $L\ge K$
and $\mu\le\delta/2$, we have
\[
 \|\tilde u\|_{L^\infty(B^+_{8\sqrt n})}\le\mu\le1,
 \qquad
 \|\tilde f\|_{L^n(B^+_{8\sqrt n})}
 \le c_e\mu\delta=\delta^2/2\le\delta.
\]
Moreover,
\[
 \frac{\mu}{L}\|f\|_{L_w^\Psi(B^+_{8\rho\sqrt n}(x_0))}
 \le \rho\mu\delta=\frac{\rho\delta^2}{2c_e}\le1.
\]
Thus \eqref{eq:22} remains valid under this normalization.
By the positive homogeneity of $F^\star$ in $X$, the
normalized operator satisfies
\[
 |\tilde F(X,0,0,x)-\tilde F^\star(X,x)|
 \le\varepsilon_*\|X\|+\frac{\mu K}{L}
 \le\delta(1+\|X\|).
\]
Arguing as in \eqref{eq:25} with
$D=B^+_{8\rho\sqrt n}(x_0)$ and $\mu=\delta/(2c_e)$, we obtain
\[
 \begin{aligned}
 \|D^2u\|_{L_w^\Psi(B^+_{\rho/2}(x_0))}
 &\le \frac{L}{\mu}
       \|D^2\tilde u\|_{L_{\tilde w}^\Psi(B^+_{1/2})}
 \le \frac{2cc_e}{\delta}L\\
 &=\frac{2cc_e}{\delta}\left(
 \frac{\|f\|_{L_w^\Psi(D)}}{\rho\delta}
 +\frac{\|u\|_{L^\infty(D)}}{\rho^2}+K\right).
 \end{aligned}
\]
The same argument gives the corresponding interior Hessian
estimate. Since the radii are fixed independently of $f$, $u$
and $K$, the covering argument and Lemma~\ref{lem:interpolation}
yield both asserted estimates.
\end{rmk}

\section{Proof of the Main Theorem}\label{sec:global}
In this section, we give the proof of our main result, Theorem~\ref{thm:main}.
To derive the global weighted Orlicz estimates for the problem (\ref{eq:1}), we use standard flattening and covering arguments by applying the interior estimates of Theorem~\ref{thm111} and boundary estimates of Theorem~\ref{thm2}.
We use both local estimates in the form given in
Remark~\ref{rmk:local-uniform-recession}, with the constant
$K$ from \eqref{cond:relative}.

\begin{proof}[Proof of Theorem~\ref{thm:main}]
\textbf{Step 1. A priori estimate.}

First suppose that $f$ is continuous and
$u\in C(\overline\Omega)$ is a viscosity solution
of \eqref{eq:1}.
Then $u$ is also an
$L^n$- and an $L^\gamma$-viscosity solution by
\cite[Proposition~2.9]{CCKS96}.
We first derive an a priori estimate and then prove
the existence of $L^\gamma$-viscosity solutions
for general data.

Let $x^1$ be a point on $\partial\Omega$. Since
$\partial\Omega$ is of class $C^{1,1}$, we can choose
a neighborhood $\mathcal N_{x^1}$ of $x^1$ and a
$C^{1,1}$-diffeomorphism
$\varphi=\varphi_{x^1}:\mathcal N_{x^1}\to B_1$
such that $\varphi(x^1)=0$,
$\varphi(\mathcal N_{x^1}\cap\Omega)=B_1^+$,
$\varphi(\mathcal N_{x^1}\cap\partial\Omega)
=B_1\cap\{x_n=0\}$, and
\[
 c_\Omega^{-1}\le|\det D\varphi(x)|\le c_\Omega
 \qquad\text{for all }x\in\mathcal N_{x^1},
\]
where $c_\Omega\ge1$ depends only on the $C^{1,1}$
regularity of $\partial\Omega$.
Here, after translating, rotating, and
rescaling the coordinates so that $x^1=0$, $\varphi$
can be written in the form
\[
 \varphi(x',x_n)=(x',x_n-g(x')),
\]
where $g$ is a local $C^{1,1}$ function describing
$\partial\Omega$, with $g(0)=0$.
The $C^{1,1}$ bounds of $\varphi$ and its inverse
depend only on the $C^{1,1}$ regularity of
$\partial\Omega$.
Setting $\psi=\varphi^{-1}$, we also have
\begin{equation}\label{eq:27}
 c_\Omega^{-1}\le|\det D\psi^{-1}(x)|\le c_\Omega
 \qquad\text{for all }x\in\mathcal N_{x^1}.
\end{equation}
By extending $g$ to a Lipschitz function on
$\mathbb R^{n-1}$, we extend $\varphi$ to a bijection
of $\mathbb R^n$ such that both $\varphi$ and its
inverse $\psi$ are Lipschitz continuous.
The Jacobian bounds in \eqref{eq:27} also hold
almost everywhere on $\mathbb R^n$, with a possibly
different constant depending only on the $C^{1,1}$
regularity of $\partial\Omega$.
Consequently, for every ball $B'$, there is a ball $B$
such that
\begin{equation}\label{ineq:ball_psi}
 \psi(B')\subset B,
 \qquad |B|\le c|\psi(B')|\le c|B'|,
\end{equation}
for some $c>0$ depending only on the $C^{1,1}$
regularity of $\partial\Omega$.

Now, we define $\tilde{w}(y)=w(\psi(y))$ and $\tilde{u}(y)=u(\psi(y))$. Then we have, for any ball $B'\subset \mathbb{R}^n$,
    $$
    \int_{B'}\tilde{w}(y)dy=\int_{B'}w(\psi(y))dy=\int_{\psi(B')}w(x)\left|\det D\psi^{-1}(x)\right|dx.
    $$
    Similarly,
    $$
    \int_{B'}\tilde{w}(y)^{-\frac{1}{i(\Phi)-1}}dy=\int_{\psi(B')}w(x)^{-\frac{1}{i(\Phi)-1}}\left|\det D\psi^{-1}(x)\right|dx.
    $$

    Thus, by means of \eqref{eq:27} and \eqref{ineq:ball_psi}, we obtain
    $$
    \int_{B'}\tilde{w}(y)dy
    \le c\int_{B}w(x)dx
     \quad \text{and} \quad
    \int_{B'}\tilde{w}(y)^{-\frac{1}{i(\Phi)-1}}dy
    \le c\int_{B}w(x)^{-\frac{1}{i(\Phi)-1}}dx
    $$
    for some ball $B$ satisfying \eqref{ineq:ball_psi}.
It follows that $\tilde w\in A_{i(\Phi)}$, with
$[\tilde w]_{i(\Phi)}\le c[w]_{i(\Phi)}$,
since
 \[
 \begin{aligned}
    \left[\tilde{w}\right]_{i(\Phi)}&=\sup_{B'}\left(\fint_{B'}\tilde{w}(y)dy\right)\left(\fint_{B'}\tilde{w}(y)^{-\frac{1}{i(\Phi)-1}}dy\right)^{i(\Phi)-1}\\
    &
\le c\sup_{B}\left(\fint_B w(x)dx\right)\left(\fint_B w(x)^{-\frac{1}{i(\Phi)-1}}dx\right)^{i(\Phi)-1}=c[w]_{i(\Phi)}<\infty,
    \end{aligned}
    \]
where both suprema are taken over all balls $B', B$ in
$\mathbb R^n$ and
$c$ depends only on $n$, $i(\Phi)$ and the Lipschitz
bounds of $\varphi$ and $\varphi^{-1}$.

        We can also check that $\tilde{u}\in C(\overline{B^+_1})$ is both an $L^n$-viscosity solution and
an $L^\gamma$-viscosity solution of
    $$
    \left\{\begin{aligned}
    \tilde{F}\left(D^2 \tilde{u},D\tilde{u},\tilde{u}, y\right) & = \tilde{f} \quad\;\text { in } B^+_1, \\
    \tilde{u} & =0 \quad\;\text { on } B_1\cap\{y_n=0\},
    \end{aligned}\right.
    $$
    where
    $$\begin{aligned}
    \tilde{F}(X,z,s,y):&=F\left(D\varphi^{T}\circ\psi(y)XD\varphi\circ\psi(y)+(zD_{ij}\varphi\circ \psi(y))_{1\le i,j \le n},zD\varphi\circ\psi(y), s, \psi(y)\right)\\
    &=F(D\varphi(\psi(y))^{T}XD\varphi(\psi(y))+zD^2\varphi(\psi(y)),z D\varphi(\psi(y)),s,\psi(y))
    \end{aligned}$$
    and $\tilde{f}(y):=f(\psi(y))$, since
    $$
    \left\{\begin{aligned}
    F\left(D^2 u,Du,u, x\right) & = f \quad\; \text { in } \mathcal{N}_{x^1}\cap\Omega, \\
    u & =0 \quad\;\text { on } \mathcal{N}_{x^1}\cap\partial \Omega.
    \end{aligned}\right.
    $$

The operator $\tilde F$ satisfies \eqref{eq:2}, with constants
controlled by the original structural constants and the uniform
$C^{1,1}$ bounds of the coordinate maps. It also satisfies  \eqref{cond:proper}
and $\tilde F(0,0,0,y)=0$. 
Here, we set $D^2\varphi=0$ wherever the second derivatives
do not exist. By composing $W^{2,p}_{\mathrm{loc}}$ test
functions with $\varphi$ and applying the chain rule,
we see that the transformed equation holds in the
$L^p$-viscosity sense for $p=n$ and $p=\gamma$.

  Next, we check that $\tilde{F}^{\star}(X,z,s,y)$ exists and
  $\tilde{F}^{\star}(D^2v,0,0,y_0)=0$ has  interior and
flat-boundary $C^{1,1}$ estimates with constant $\tilde{c}_{\star}$ for any $y_0\in\overline{B_1^+}$.
 Define $A(y):=D\varphi \circ \psi(y)=D\varphi(\psi(y))$. By using the uniform ellipticity condition of $F$, we have
    \[
\vcenter{\hbox{\begin{adjustbox}{max width=\linewidth}$\displaystyle \begin{aligned}
    &\lim_{\mu \to 0^+}\left|\mu F(\mu^{-1} A(y)^{T}X A(y)+zD^2\varphi(\psi(y)),zA(y),s,\psi(y))-\mu F(\mu^{-1} A(y)^{T}X A(y), zA(y),s,\psi(y))\right|\\
    &\le \lim_{\mu \to 0^+}c \mu\|zD^2\varphi(\psi(y))\|=0,
    \end{aligned}$\end{adjustbox}}}
\]
    which means
    \[ \begin{aligned}
   & \lim_{\mu \to 0^+}\mu F(\mu^{-1} A(y)^{T}X A(y)+zD^2\varphi(\psi(y)), zA(y),s,\psi(y))\\
    &\quad =\lim_{\mu\to 0^+}\mu F(\mu^{-1} A(y)^{T}X A(y), zA(y),s,\psi(y)).
 \end{aligned} \]
    Thus
    \begin{equation}\label{eq:28}
    \begin{aligned}
   & \tilde{F}^{\star}(X,z,s,y)=\lim_{\mu \to 0^+ }\mu \tilde{F}(\mu^{-1}X,z,s,y)\\
   &=\lim_{\mu \to 0^+}\mu F(\mu^{-1} A(y)^{T}X A(y)+zD^2\varphi(\psi(y)), zA(y), s,\psi(y))\\
    &=\lim_{\mu \to 0^+}\mu F(\mu^{-1} A(y)^{T}X A(y),zA(y),s,\psi(y))=F^{\star}( A(y)^{T}X A(y), zA(y),s,\psi(y)).
    \end{aligned}
\end{equation}
    Since $F^{\star}(X,z,s,x)$ exists, we observe that so does $\tilde{F}^{\star}(X,z,s,y)$. In addition, using  the convexity and uniform ellipticity
of $F^\star(\cdot,0,0,x)$,
we can conclude that
$\tilde{F}^{\star}(D^2v,0,0,y_0)=0$ has interior and
flat-boundary $C^{1,1}$ estimates with constant $\tilde{c}_{\star}$ for any $y_0\in\overline{B_1^+}$
in virtue of \eqref{eq:28}.

 Finally, we also see that $\tilde{F}^{\star}$ satisfies (\ref{eq:13}). Indeed, we derive
    \[
 \begin{aligned}
 \beta_{\tilde F^\star}(y,y_0)
 &=\sup_{X\in S(n)\setminus\{0\}}
 \frac{|\tilde F^\star(X,0,0,y)
       -\tilde F^\star(X,0,0,y_0)|}{\|X\|}\\
      &=\sup_{X\in S(n)\setminus  \left\{0\right\}}\frac{
       |F^\star(A(y)^TXA(y),0,0,\psi(y))
        -F^\star(A(y_0)^TXA(y_0),0,0,\psi(y_0))|}{\|X\|}\\
 &\le
 \sup_{X\in S(n)\setminus\{0\}}
 \frac{\bigl|F^\star(A(y)^TXA(y),0,0,\psi(y))
       -F^\star(A(y)^TXA(y),0,0,\psi(y_0))\bigr|}
      {\|X\|}\\
 &\quad+
 \sup_{X\in S(n)\setminus\{0\}}
 \frac{\bigl|F^\star(A(y)^TXA(y),0,0,\psi(y_0))
       -F^\star(A(y_0)^TXA(y_0),0,0,\psi(y_0))\bigr|}
      {\|X\|}\\
 &\le \|A(y)\|^2\beta_{F^\star}(\psi(y),\psi(y_0))
 +c\sup_{X\in S(n)\setminus\{0\}}
 \frac{\|A(y)^TXA(y)-A(y_0)^TXA(y_0)\|}{\|X\|}\\
 &\le c\beta_{F^\star}(\psi(y),\psi(y_0))
       +c|A(y)-A(y_0)|,
 \end{aligned}
\]
where we used the uniform ellipticity of $F^\star$,
the boundedness of $A$, and the identity
\[
 A(y)^TXA(y)-A(y_0)^TXA(y_0)
 =(A(y)-A(y_0))^TXA(y) +A(y_0)^TX(A(y)-A(y_0)).
\]

We note that for $y_0\in\overline{B_1^+}$ and  $0<r\le 1$,
the Lipschitz continuity of $\psi$ implies
$
 \psi(B_r(y_0)\cap B_1^+)
 \subset B_{\tilde{c} r}(\psi(y_0))\cap\Omega
$
for some $\tilde{c}\ge1$. 
Then by \eqref{eq:27} and the fact that
$|B_r(y_0)\cap B_1^+|\ge c(n)r^n$ for $0<r\le1$,
we obtain
\[
 \bigg(
 \fint_{B_r(y_0)\cap B_1^+}
 \beta_{F^\star}(\psi(y),\psi(y_0))^n\,dy
 \bigg)^{1/n}\le c\bigg(
 \fint_{B_{\tilde{c}r}(\psi(y_0))\cap\Omega}
 \beta_{F^\star}(x,\psi(y_0))^n\,dx
 \bigg)^{1/n} \le c\delta,
\]
provided $\tilde{c}r\le r_0$.
Combining this estimate with the preceding bound for
$\beta_{\tilde F^\star}$ and using the Lipschitz
continuity of $A$, we obtain
\[
 \bigg(
 \fint_{B_r(y_0)\cap B_1^+}
 \beta_{\tilde F^\star}(y,y_0)^n\,dy
 \bigg)^{1/n}
 \le c\delta+cr,
\]
where $c$ also depends on the Lipschitz bound of $A$.
Since $[\tilde w]_{i(\Phi)}\le c[w]_{i(\Phi)}$ and the
structural constants are uniform, the small constant
$\delta_0$ for the flat-boundary estimate in
Remark~\ref{rmk:local-uniform-recession} can be chosen
independently of the boundary point $x^1\in\partial\Omega$.
Choosing $\delta$ and then $r_1>0$ sufficiently small so that
$c\delta\le \frac{\delta_0}{2}$,
$cr_1\le \frac{\delta_0}{2}$ and
$\tilde c r_1\le r_0$, we obtain \eqref{eq:13}
for $\tilde F^\star$, with $\delta$ replaced by $\delta_0$
and $r_0$ replaced by $r_1$.

Furthermore, by \eqref{cond:relative}, we have
\[
\begin{split}
 &|\tilde F(X,0,0,y)-\tilde F^\star(X,0,0,y)|\\
 &\quad =
 |F(A(y)^TXA(y),0,0,\psi(y))
 -F^\star(A(y)^TXA(y),0,0,\psi(y))|\\
 &\quad \le \varepsilon_*\|A(y)^TXA(y)\|+K
 \le c\varepsilon_*\|X\|+K,
\end{split}
\]
where $c\ge1$ is a uniform upper bound for $\|A(y)\|^2$.
Choosing $\varepsilon_*$ sufficiently small, we obtain
the required approximation bound with the same $K$
in all boundary neighborhoods.

Moreover, by \eqref{eq:27}, we have
$\tilde w(B_1^+)\le c w(\Omega)$.
For $g\in L_{\tilde w}^\Psi(B_1^+)$, we extend
$g\circ\varphi$ by zero outside $\psi(B_1^+)$ in $\Omega$.
Then by \eqref{eq:27} and Lemma~\ref{emb}, we obtain
\[
 \|g\|_{L^n(B_1^+)}
 \le c\|g\circ\varphi\|_{L^n(\Omega)}
 \le c\|g\circ\varphi\|_{L_w^\Psi(\Omega)}
 \le c\|g\|_{L_{\tilde w}^\Psi(B_1^+)}.
\]
Thus, the embedding constant in \eqref{est:emb} for $\tilde w$
can be chosen independently of $x^1\in\partial\Omega$.
Applying Remark~\ref{rmk:local-uniform-recession}, we obtain
\begin{equation}\label{est:tilde_u}
 \|\tilde u\|_{W_{\tilde w}^{2,\Psi}(B^+_{1/2})}
 \le c\big(
 \|\tilde f\|_{L_{\tilde w}^\Psi(B^+_1)}
 +\|\tilde u\|_{L^\infty(B^+_1)}+K
 \big).
\end{equation}
%
%

%
Since $u=\tilde u\circ\varphi$, we note that
\( D_x u (x) = D_y \tilde u(\varphi(x))D\varphi(x)\)
and
\[
 D_x^2u(x)
 =D\varphi(x)^T
   D_y^2\tilde u(\varphi(x))D\varphi(x)
 +\sum_{i=1}^{n}
   \frac{\partial\tilde u}{\partial y_i}(\varphi(x))
   D_x^2\varphi_i(x)
\]
for almost every $x\in\psi(B^+_{1/2})$.
By the
$C^{1,1}$ bounds of $\varphi$, we have
\[
 |D_xu(x)|\le c|D_y\tilde u(\varphi(x))|,
 \qquad
 |D_x^2u(x)|
 \le c\bigl(
 |D_y^2\tilde u(\varphi(x))|
 +|D_y\tilde u(\varphi(x))|
 \bigr)
\]
for almost every $x\in\psi(B^+_{1/2})$.
Using \eqref{eq:27} and \eqref{est:tilde_u},
we obtain
\begin{equation}\label{est:boundary}
 \begin{aligned}
 \|u\|_{W_w^{2,\Psi}(\psi(B^+_{1/2}))}
 &\le c\|\tilde u\|_{W_{\tilde w}^{2,\Psi}(B^+_{1/2})}\\
 &\le c\bigl(\|f\|_{L_w^\Psi(\psi(B^+_1))}
 +\|u\|_{L^\infty(\psi(B^+_1))}+K\bigr)\\
 &\le c\bigl(\|f\|_{L_w^\Psi(\Omega)}
 +\|u\|_{L^\infty(\Omega)}+K\bigr).
 \end{aligned}
\end{equation}

 By a standard covering argument, we can find
\[
 \Omega\subset
 \bigcup_{i=1}^{N_1}\psi_i(B_{1/2}^+)
 \cup\bigcup_{j=1}^{N_2}B_{\rho/2}(x^{N_1+j}),
\]
where $\psi_i:=\varphi_{x^i}^{-1}$ and
$B_\rho(x^{N_1+j})\Subset\Omega$ for
$j=1,\ldots,N_2$ and $\rho \in (0, r_0]$ is fixed.
%
For each $j=1,\ldots,N_2$, let
$w_\rho(y)=\rho^n w(x^{N_1+j}+\rho y)$.
Then $[w_\rho]_{i(\Phi)}=[w]_{i(\Phi)}$.
Since $\rho\le r_0$, applying the interior estimate in
Remark~\ref{rmk:local-uniform-recession} to
$\rho^{-2}u(x^{N_1+j}+\rho\,\cdot)$ with the weight
$w_\rho$ and using a change of variables, we obtain
\[
 \begin{aligned}
 \|u\|_{W_w^{2,\Psi}(B_{\rho/2}(x^{N_1+j}))}
 &\le c\bigl(
 \|f\|_{L_w^\Psi(B_\rho(x^{N_1+j}))}
 +\|u\|_{L^\infty(B_\rho(x^{N_1+j}))}+K
 \bigr)\\
 &\le c\bigl(
 \|f\|_{L_w^\Psi(\Omega)}
 +\|u\|_{L^\infty(\Omega)}+K
 \bigr),
 \end{aligned}
\]
where $c$ also depends on $\rho$ but is independent of $j$.
Combining these estimates with the boundary estimates
\eqref{est:boundary} on $\psi_i(B^+_{1/2})$,
$i=1,\ldots,N_1$, we obtain
\begin{equation}\label{eq:global}
 \begin{aligned}
 \|u\|_{W_w^{2,\Psi}(\Omega)}
 &\le
 \sum_{i=1}^{N_1}
 \|u\|_{W_w^{2,\Psi}(\psi_i(B^+_{1/2}))}
 +\sum_{j=1}^{N_2}
 \|u\|_{W_w^{2,\Psi}(B_{\rho/2}(x^{N_1+j}))}\\
 &\le c\bigl(
 \|f\|_{L_w^\Psi(\Omega)}
 +\|u\|_{L^\infty(\Omega)}+K
 \bigr).
 \end{aligned}
\end{equation}

To obtain the resulting estimate \eqref{eq:main}, we now eliminate the term
$\|u\|_{L^\infty(\Omega)}$ from \eqref{eq:global}.
By the condition  \eqref{cond:proper}, the structural condition \eqref{eq:2}
and $F(0,0,0,x)=0$, we have, in the viscosity sense,
\[
 \begin{aligned}
 f&=F(D^2u,Du,u,x)
 \le F(D^2u,Du,0,x)
 \le\mathcal P^+(D^2u)+\kappa|Du|
 &&\text{in }\{u>0\},\\
 f&=F(D^2u,Du,u,x)
 \ge F(D^2u,Du,0,x)
 \ge\mathcal P^-(D^2u)-\kappa|Du|
 &&\text{in }\{u<0\}.
 \end{aligned}
\]
Since $\mathcal P^+(-X)=-\mathcal P^-(X)$,
the second inequality implies
\[
 \mathcal P^+(D^2(-u))+\kappa|D(-u)|
 \ge-f
 \qquad\text{in }\{u<0\}.
\]
Then applying the ABP maximum principle
\cite[Theorem~1.7]{Win09} to $u$ and $-u$, and using
Lemma~\ref{emb}, we conclude
\begin{equation}\label{eq:ubdd}
 \|u\|_{L^\infty(\Omega)}
 \le c\|f\|_{L^n(\Omega)}
 \le c\|f\|_{L_w^\Psi(\Omega)}.
\end{equation}
Therefore, combining \eqref{eq:global} and \eqref{eq:ubdd},
we obtain \eqref{eq:main}.

    \medskip
\noindent\textbf{Step 2. Existence and Uniqueness.}
Since $\Psi\in\Delta_2$ and $w(\Omega)<\infty$,
$\tilde\Phi(x,t)=w(x)\Psi(t)$ satisfies $\Delta_2$
and has no singular points in the sense of \cite{KZ22}. Then by the density of smooth functions in
\cite[Corollary~12]{KZ22} for the Musielak--Orlicz space
$L^{\tilde\Phi}(\Omega)$, with
$\tilde\Phi(x,t)=w(x)\Psi(t)$, we can choose
$f_j\in C_c^\infty(\Omega)$ such that
$\|f_j-f\|_{L_w^\Psi(\Omega)}\to0$.

By Lemma~\ref{emb}, $L_w^\Psi(\Omega)$ is continuously embedded into $L^\gamma(\Omega)$ for some $\gamma=n\tilde q>n$.
 Then we also have
\(
 \|f_j-f\|_{L^\gamma(\Omega)}
 \le c\|f_j-f\|_{L_w^\Psi(\Omega)}
 \rightarrow0.
\)
Moreover, the convergence of $f_j$ to $f$ in
$L_w^\Psi(\Omega)$ implies that
$ \sup_j\|f_j\|_{L_w^\Psi(\Omega)}<\infty,$ and
$ \|f_j\|_{L_w^\Psi(\Omega)}
 \rightarrow \|f\|_{L_w^\Psi(\Omega)}$.

 Since $\partial\Omega$ is of class $C^{1,1}$, it satisfies
a uniform exterior sphere condition.
By the continuity of $F$, the structural condition
\eqref{eq:2}, the condition  \eqref{cond:proper} and $F(0,0,0,x)=0$, Proposition~1.11 in
\cite{Win09} yields, for each $j$,
the existence of a $C$-viscosity solution
$u_j\in C(\overline\Omega)$ of
\begin{equation}\label{pb:u_j}
 \begin{cases}
 F(D^2u_j,Du_j,u_j,x)=f_j&\text{in }\Omega,\\
 u_j=0&\text{on }\partial\Omega.
 \end{cases}
\end{equation}
 By virtue of \cite[Proposition~2.9]{CCKS96}, we note that $u_j$ is also
an $L^n$-viscosity solution and an $L^\gamma$-viscosity solution of \eqref{pb:u_j}.
Applying the a priori estimate \eqref{eq:main} established in Step~1,
we obtain
\begin{equation}\label{est:uniform_approximation}
 \|u_j\|_{W_w^{2,\Psi}(\Omega)}
 \le c\bigl(\|f_j\|_{L_w^\Psi(\Omega)}+K\bigr),
\end{equation}
where both $c$ and $K$ are independent of $j$.
 Hence, since $ \sup_j\|f_j\|_{L_w^\Psi(\Omega)}<\infty,$
it follows that
\(
 \sup_j\|u_j\|_{W_w^{2,\Psi}(\Omega)}<\infty.
\)
From Lemma~\ref{emb}, we obtain
 \(
 \sup_j\|u_j\|_{W^{2,\gamma}(\Omega)} \le  c \sup_j\|u_j\|_{W_w^{2,\Psi}(\Omega)}<\infty.
\)

   Since $\{u_j\}$ is bounded in the reflexive space
$W_w^{2,\Psi}(\Omega)$, which is continuously embedded
in $W^{2,\gamma}(\Omega)$, and
$W^{2,\gamma}(\Omega)$ is compactly embedded in $C(\overline\Omega)$,
we may pass to a subsequence to find
$u\in W_w^{2,\Psi}(\Omega)\cap W^{2,\gamma}(\Omega)$
such that $u_j\rightharpoonup u$ in $W_w^{2,\Psi}(\Omega)$
and in $W^{2,\gamma}(\Omega)$, and $u_j\to u$
uniformly on $\overline\Omega$.
Since $u_j=0$ on $\partial\Omega$, the uniform convergence
implies that $u=0$ on $\partial\Omega$.

Fix a ball $B_r(x_0)\Subset\Omega$ and a test function
$\phi\in W^{2,\gamma}(B_r(x_0))$, and set
\[
 \begin{aligned}
 s_j(x)&:=F(D^2\phi(x),D\phi(x),u_j(x),x)-f_j(x) \quad\text{and}\\
 s(x)&:=F(D^2\phi(x),D\phi(x),u(x),x)-f(x).
 \end{aligned}
\]
By the structure condition \eqref{eq:2}, we have
\[
 |s_j(x)-s(x)|
 \le\nu|u_j(x)-u(x)|+|f_j(x)-f(x)|
 \qquad\text{for a.e. }x\in B_r(x_0).
\]
Therefore, we derive
\[
 \|s_j-s\|_{L^\gamma(B_r(x_0))}
 \le\nu|B_r(x_0)|^{1/\gamma}
       \|u_j-u\|_{L^\infty(\Omega)}
       +\|f_j-f\|_{L^\gamma(\Omega)} \rightarrow0.
\]
Applying Lemma~\ref{sta} to both subsolutions and
supersolutions, we conclude that $u$ is an
$L^\gamma$-viscosity solution of \eqref{eq:1}.

Finally, from weak lower semicontinuity of the norm and
\eqref{est:uniform_approximation}, we obtain
\[
 \|u\|_{W_w^{2,\Psi}(\Omega)}
 \le\liminf_{j\to\infty}
       \|u_j\|_{W_w^{2,\Psi}(\Omega)}
 \le c\bigl(\|f\|_{L_w^\Psi(\Omega)}+K\bigr),
\]
which proves \eqref{eq:main} for general data.

Since $u\in W^{2,\gamma}(\Omega)$, the
$L^\gamma$-viscosity solution $u$ is a strong solution
by \cite[Corollary~3.7]{CCKS96}. In particular,
\[
 F(D^2u,Du,u,x)=f(x)
 \qquad\text{for a.e. }x\in\Omega.
\]
Let $v\in C(\overline\Omega)$ be another
$L^\gamma$-viscosity solution of \eqref{eq:1}.
It is clear that $v=u$ on $\partial \Omega$.
Since $u$ is a strong supersolution and $v$ is
an $L^\gamma$-viscosity subsolution, Lemma~\ref{lem:com}
yields
$v\le u$ in $\Omega$.
Applying the same lemma with $u$ as a strong subsolution
and $v$ as an $L^\gamma$-viscosity supersolution, we also have
 $u\le v$ in $\Omega$.
Hence, $u=v$ in $\Omega$, which proves uniqueness
and completes the proof.

\end{proof}
%
\subsection*{Data availability} No datasets were generated or analyzed during this study.
\subsection*{Conflict of Interest} The authors declare no conflict of interest.
\subsection*{AI statement}
ChatGPT was used to assist in reviewing the mathematical proofs and polishing the language.


\begin{thebibliography}{99}
\setlength{\baselineskip}{11.4pt}

\bibitem{AG}
C. Amrouche and V. Girault:
\textit{Decomposition of vector spaces and application to
the Stokes problem in arbitrary dimension},
Czechoslovak Math. J., \textbf{44} (1994), 109--140.

\bibitem{Bes24} J. S. Bessa: \textit{Weighted Orlicz regularity for fully nonlinear elliptic equations with oblique derivative at the boundary via asymptotic operators}, J. Funct. Anal. 286 (2024), no. 4, 110295.

\bibitem{BdSFR23}
J. S. Bessa, J. V. da Silva, M. N. B. Frederico and G. C. Ricarte:
\textit{Sharp Hessian estimates for fully nonlinear elliptic equations
under relaxed convexity assumptions, oblique boundary conditions
and applications},
J. Differential Equations 367 (2023), 451--493.

\bibitem{BHL25}
S.-S. Byun, J. Han and M. Lee:
\textit{Regularity for fully nonlinear elliptic equations in generalized Orlicz spaces},
Calc. Var. Partial Differential Equations 65 (2026), Paper No. 266.

\bibitem{BLO17} S. Byun, M. Lee and J. Ok: \textit{Weighted regularity estimates in Orlicz spaces for fully nonlinear elliptic equations}, Nonlinear Anal. 162 (2017), 178--196.

\bibitem{BLP16} S. Byun, M. Lee and D. Palagachev: \textit{Hessian estimates in weighted Lebesgue spaces for fully nonlinear elliptic equations}, J. Differential Equations 260 (2016), no. 5, 4550--4571.

\bibitem{BOPS16} S. Byun, J. Ok, D. K. Palagachev and L. G. Softova: \textit{Parabolic systems with measurable coefficients in weighted Orlicz spaces}, Commun. Contemp. Math. 18 (2016), no. 2, 1550018, 19 pp.

\bibitem{Caf89} L. A. Caffarelli: \textit{Interior a priori estimates for solutions of fully nonlinear equations}, Ann. of Math. (2) 130 (1989), no. 1, 189--213.

\bibitem{CCbook95} L. A. Caffarelli and X. Cabr\'e: \textit{Fully nonlinear elliptic equations}, American Mathematical Society Colloquium Publications, vol. 43, American Mathematical Society, Providence, RI, 1995.

\bibitem{CCKS96} L. A. Caffarelli, M. G. Crandall, M. Kocan and A. \'Swi{\fontencoding{T1}\fontfamily{lmr}\selectfont\k{e}}ch: \textit{On viscosity solutions of fully nonlinear equations with measurable ingredients}, Comm. Pure Appl. Math. 49 (1996), no. 4, 365--398.

\bibitem{CH03}
L. A. Caffarelli and Q. Huang:
\textit{Estimates in the generalized Campanato--John--Nirenberg
spaces for fully nonlinear elliptic equations},
Duke Math. J. 118 (2003), no. 1, 1--17.

\bibitem{daR19} J. V. da Silva and G. C. Ricarte: \textit{An asymptotic treatment for non-convex fully nonlinear elliptic equations: global Sobolev and BMO type estimates}, Commun. Contemp. Math. 21 (2019), no. 7, 1850053.

\bibitem{DK19}
H. Dong and N. V. Krylov:
\textit{Fully nonlinear elliptic and parabolic equations in weighted and mixed-norm Sobolev spaces},
Calc. Var. Partial Differential Equations 58 (2019), Paper No. 145.

\bibitem{DKL13}
H. Dong, N. V. Krylov and X. Li:
\textit{On fully nonlinear elliptic and parabolic equations
with VMO coefficients in domains},
St. Petersburg Math. J. 24 (2013), no. 1, 39--69.

\bibitem{Esc93}
L. Escauriaza:
\textit{$W^{2,n}$ a priori estimates for solutions
to fully nonlinear equations},
Indiana Univ. Math. J. 42 (1993), no. 2, 413--423.

\bibitem{Ev82}
L. C. Evans:
\textit{Classical solutions of fully nonlinear, convex,
second-order elliptic equations},
Comm. Pure Appl. Math. 35 (1982), no. 3, 333--363.

\bibitem{Gra09} L. Grafakos: \textit{Modern Fourier analysis}, Graduate Texts in Mathematics, vol. 250, Springer, New York, 2009.

\bibitem{GuPe77} J. Gustavsson and J. Peetre: \textit{Interpolation of Orlicz spaces}, Studia Math. 60 (1977), no. 1, 33--59.

\bibitem{JLW07} H. Jia, D. Li and L. Wang: \textit{Regularity in Orlicz spaces for the Poisson equation}, Manuscripta Math. 122 (2007), no. 3, 265--275.

\bibitem{KZ22}
A. Kami\'nska and M. \.{Z}yluk:
\textit{Density of smooth functions in Musielak--Orlicz spaces},
Banach J. Math. Anal., \textbf{16} (2022), Article 55.

\bibitem{KeTo82} R. A. Kerman and A. Torchinsky: \textit{Integral inequalities with weights for the Hardy maximal function}, Studia Math. 71 (1982), 277--284.

\bibitem{KoKr91} V. Kokilashvili and M. Krbec: \textit{Weighted inequalities in Lorentz and Orlicz spaces}, World Scientific Publishing Co., Inc., River Edge, NJ, 1991.

\bibitem{KrRu61} M. A. Krasnosel\'{}ski\v{i} and Ya. B. Ruticki\v{i}: \textit{Convex functions and Orlicz spaces}, translated from the first Russian edition by L. F. Boron, P. Noordhoff Ltd., Groningen, 1961.

\bibitem{Kry84} N. V. Krylov: \textit{Boundedly nonhomogeneous elliptic and parabolic equations in a domain}, Math. USSR-Izv. 22 (1984), no. 1, 67--97.

\bibitem{Kry13} N. V. Krylov:
\textit{On the existence of $W_p^2$ solutions for fully nonlinear
elliptic equations under relaxed convexity assumptions},
Comm. Partial Differential Equations 38 (2013), no. 4, 687--710.

\bibitem{Kry17} N. V. Krylov:
\textit{On the existence of $W_p^2$ solutions for fully nonlinear
elliptic equations under either relaxed or no convexity assumptions},
Commun. Contemp. Math. 19 (2017), no. 6, 1750009.

\bibitem{Lee19} M. Lee: \textit{Weighted Orlicz regularity estimates for fully nonlinear elliptic equations with asymptotic convexity}, Commun. Contemp. Math. 21 (2019), no. 4, 1850024, 29 pp.

\bibitem{LiLi18}
D. Li and Z. Li: \textit{Global $W^{2,\delta}$ estimates for singular fully nonlinear elliptic equations with $L^n$ right hand side terms}, Nonlinear Anal. 172 (2018), 216--232.

\bibitem{PT16} E. A. Pimentel and E. V. Teixeira: \textit{Sharp Hessian integrability estimates for nonlinear elliptic equations: an asymptotic approach}, J. Math. Pures Appl. (9) 106 (2016), no. 4, 744--767.

\bibitem{Ste93} E. M. Stein: \textit{Harmonic analysis: real-variable methods, orthogonality, and oscillatory integrals}, with the assistance of Timothy S. Murphy, Princeton Mathematical Series, vol. 43, Monographs in Harmonic Analysis, III, Princeton University Press, Princeton, NJ, 1993.

\bibitem{Tur00} B. O. Turesson: \textit{Nonlinear potential theory and weighted Sobolev spaces}, Lecture Notes in Mathematics, vol. 1736, Springer-Verlag, Berlin, 2000.

\bibitem{Win09} N. Winter: \textit{$W^{2,p}$ and $W^{1,p}$-estimates at the boundary for solutions of fully nonlinear, uniformly elliptic equations}, Z. Anal. Anwend. 28 (2009), no. 2, 129--164.

\end{thebibliography}
\end{document}